\documentclass{article}

\usepackage[T1]{fontenc}
\usepackage[utf8]{inputenc}
\usepackage{amsmath}
\usepackage[sc]{mathpazo}       %
\usepackage{microtype}         
\usepackage{dsfont}
\usepackage{latexsym}

\usepackage[hmarginratio=1:1,top=23mm,columnsep=20pt]{geometry}
\usepackage{fancyhdr}
\usepackage{amsmath}
\usepackage{amsfonts}
\usepackage{amssymb}
\usepackage{mathtools}

\usepackage{graphicx}
\usepackage{float}
\usepackage{xcolor}
\usepackage{rotating}

\usepackage[hang, small, labelfont=bf, up, textfont=it, up]{caption}
\usepackage{subcaption} 

\usepackage{booktabs}
\usepackage{multirow}
\usepackage{bigstrut}
\usepackage{array}
\usepackage{tabularx}
\usepackage{pdflscape}
\usepackage{adjustbox}
\usepackage{longtable}
\usepackage{ragged2e}
\usepackage{setspace}

\usepackage[linesnumbered,ruled,vlined]{algorithm2e}
\usepackage{makeidx}

\usepackage{cite}
\usepackage[normalem]{ulem}
\usepackage{hyperref}

\newtheorem{theorem}{Theorem}[section]
\newtheorem{lemma}[theorem]{Lemma}

\newtheorem{remark}[theorem]{Remark}

\SetKwInput{KwInitialization}{Initialization}
\SetKwInput{KwOutput}{Output}

\def\QED{~\rule[-1pt]{6pt}{6pt}\par\medskip}

\newenvironment{proof}{{\bf Proof\ }}{ \hfill \QED}

\date{}

\begin{document}
	\title{\large\bf A family of spectral restart conjugate gradient methods with iterative complexity, and their applications to image restoration\thanks{Preprint submitted to \emph{Optimization Methods and Software}.}}
	\author{%
		\small\bfseries Hassan Mohammad\textsuperscript{1,2},  Muhammad Sulaiman Muhammad\textsuperscript{1}, Kabir Mohammed,\textsuperscript{1, 3}
		Hayoung Choi,\textsuperscript{2}\thanks{Corresponding author: H. Choi (hayoung.choi@knu.ac.kr), Nonlinear Dynamics \& Mathematical Application Center, Department of Mathematics, Kyungpook National University, Daegu 41566, Republic of Korea.}
		\\[1mm]
		\footnotesize\textit{\textsuperscript{1}Numerical Optimization Research Group, Department of Mathematical Sciences,}%
		\\[-0.4em]
		\footnotesize\textit{Faculty of Physical Sciences, Bayero University, Kano. Kano, Nigeria.}\\
		\footnotesize\textit{\textsuperscript{2}Nonlinear Dynamics \& Mathematical Application Center,}%
		\\[-0.4em]
		\footnotesize\textit{Department of Mathematics, Kyungpook National University, Daegu 41566, Republic of Korea. }\\%
            \footnotesize\textit{\textsuperscript{3} Department of Mathematics, Federal University Gashua.}
	}	
	
	\maketitle 
	
	\begin{abstract}
		In this paper, we propose a novel family of spectral restart conjugate gradient methods (HM-SCG) for solving large-scale unconstrained optimization problems. To address the numerical instability and lack of sufficient descent often observed in classical spectral methods, we introduce a dynamic positive-part spectral parameter $\theta_k$ that structurally guarantees sufficient descent independent of the line search procedure or the specific choice of conjugate gradient parameter $\beta_k$. Furthermore, we couple this spectral scaling with a dual-criteria restart mechanism that simultaneously monitors momentum boundedness and consecutive gradient alignment; when either condition is violated to avoid algorithmic jamming, the algorithm switches to a flexible restart direction constructed using an arbitrary auxiliary vector. We establish the global convergence of the proposed family under standard weak Wolfe line search conditions, alongside deriving an explicit $O(\epsilon^{-2})$ iteration complexity bound under the Armijo rule. Numerical experiments on 139 benchmark problems (dimensions 2 to 50{,}000) show that the proposed method solves more problems and, on the problems solved by all compared methods, needs fewer iterations than the recent JPLJ, iFR and KD methods; ablation and sensitivity studies indicate which components matter. In salt-and-pepper image restoration it gives slightly higher PSNR than iFR and JPLJ, and a lower computing time at high noise levels, the differences in PSNR being small.
	\end{abstract}

	\vspace{0.5cm}
	
	\section{Introduction}
	Optimization is a branch of applied mathematics focused on identifying optimal solutions within complex control and decision-making problems. It plays a vital role in various scientific and engineering applications, prominently featuring in compressive sensing\cite{abubakar2019}, image restoration \cite{jiang2021}, and machine learning\cite{kim2023, kingma2015, hao2021}. In this paper, we consider the following unconstrained minimization problem:
\begin{equation} \label{prob}
	\min_{x \in \mathbb{R}^n} f(x),
\end{equation}
 where $f: \mathbb{R}^n \to \mathbb{R}$ is continuously differentiable function whose gradient $g(x) = \nabla f(x)$ is available. Among the iterative methods utilized to solve \eqref{prob}, the conjugate gradient (CG) method stands out as a highly effective approach for large-scale optimization problems. Its sustained popularity stems from its algorithmic simplicity, minimal memory requirements, robust local convergence properties, and broad applicability across diverse engineering domains \cite{liu2011two, livieris2013new, risler2000iterative, wu2004conjugate, waziri2022, sulaiman2022, mohammad2025diagonal}. They generates a sequence of iterative approximations $\{x_k\}$ via the recurrence $x_{k+1} = x_k + \alpha_k d_k$, where $\alpha_k > 0$ is a step size typically determined by an inexact line search, and $d_k$ is the search direction defined as:
\begin{equation} \label{cg_dir}
	d_k = 
	\begin{cases} 
		-g_k, & \text{if } k=0, \\ 
		-g_k + \beta_k d_{k-1}, & \text{if } k \geq 1.
	\end{cases}
\end{equation}
Here, $\beta_k$ is the conjugate parameter, the formulation of which dictates the specific CG method. The step size $\alpha_k$ is commonly computed using standard inexact line searches, such as the weak Wolfe conditions: 
\begin{align} \label{WWL}
	f(x_k + \alpha_k d_k) \leq f(x_k) + \delta \alpha_k  g_{k}^T d_k,\quad
	g(x_k + \alpha_k d_k)^T d_k \geq \sigma g_{k}^T d_k,
\end{align}
or the strong Wolfe conditions:
\begin{align} \label{SWL}
	f(x_k + \alpha_k d_k) \leq f(x_k) + \delta \alpha_k  g_{k}^T d_k,\quad
	\vert g(x_k + \alpha_k d_k)^T d_k \vert \leq \sigma \vert g_{k}^T d_k \vert,
\end{align}
where $0 < \delta < \sigma < 1$. Alternatively, the Armijo line search determines the step size as $\alpha_k = \max \{\tau^j : j=0, 1, 2, \dots\}$ such that:
\begin{align} \label{AL}
	f(x_k + \alpha_k d_k) \leq f(x_k) + \delta \alpha_k  g_{k}^T d_k.
\end{align}
\( \tau, \delta \in (0, 1). \)
Classical choices of $\beta_k$ are the Hestenes-Stiefel (HS) \cite{hestenes1952methods}, Fletcher-Reeves (FR)
\cite{fletcher1964function}, Polak-Ribi\`ere-Polyak (PRP) \cite{polak1969note, polyak1969conjugate}, Dai-Yuan (DY) \cite{dai1999nonlinear},
conjugate descent (CD) \cite{fletcher1987practical} and Liu-Storey (LS) \cite{liu1991efficient} parameters. FR, DY and CD have strong global convergence guarantees \cite{al-baali1985descent, dai2000nonlinear, nocedal1999numerical} but are often slow or jam in
practice, whereas PRP, HS and LS are usually more efficient but lack global convergence for general non-convex functions without modification \cite{powell1984nonconvex}.
To bridge the gap between theoretical reliability and numerical efficiency, the spectral conjugate gradient (SCG) method was introduced by Birgin and Martínez \cite{birgin2001}, drawing inspiration from the Barzilai-Borwein method \cite{barzilai1988}. The SCG method modifies the classical search direction to: 
		\begin{align} \label{SCG}
			d_k = -\theta_k g_k + \beta_k d_{k-1}, 
		\end{align}
		where $\theta_k$ is a spectral parameter. By incorporating second-order information through spectral scaling, SCG methods generally achieve faster convergence and improved numerical stability. However, a significant challenge in SCG methods is selecting a spectral parameter $\theta_k$ that guaranties the sufficient descent condition, namely, $g_k^T d_k \leq -c \|g_k\|^2$ which is crucial for global convergence \cite{al-baali1985descent, jiang2024}, to overcome the issue,  Zhang et. al.\cite{zhang2006} proposed a spectral conjugate parameter (SCGM) based on FR CGM, the proposed SCGM satisfied the sufficient descent condition and is globally convergent under the mild assumption and weak Wolfe line search. Dai and Tian \cite{dai2011global} used the similar approach as Zhang \cite{zhang2006}  to design a spectral conjugate gradient method base on PRP parameter,  that is globally convergence. Another spectral parameter is proposed by Jian et. al. \cite{jian2022two}  based on \eqref{SWL}. Jiang et. al. \cite{jiang2022improved} proposed two spectral parameters which ensure the sufficient descent condition is satisfied. Recently, Jiang et. al.  \cite{jiang2024} introduced two classes of bounded spectral parameters, $\theta_k$, which are defined alongside a truncated conjugate parameter, $\beta_k$, to enforce a bounded search direction satisfying $\| d_k\| \leq \omega \| g_k \|$ for some constant $\omega > 0$: \( \beta_k^{\mathrm{JPLJ}} = \min\left\{ \beta_k, \; \rho \frac{\|g_k \|}{ \|d_k \|} \right\},\) where $0 \leq \eta < 1$,  and $\beta_k$ represents any non-negative conjugate parameter. Although their search direction guaranties the sufficient descent condition when $0 \leq \rho < 1$, an excessively small choice of $\rho$ causes the truncation term $\rho \frac{\|g_k\|}{\|d_k\|}$ to consistently dominate and override the primary conjugate parameter $\beta_k$. Numerical experiments demonstrate that this over-reliance on the truncation term significantly degrades practical computational performance. To overcome this limitation, the authors suggested employing a restart strategy to explicitly construct a sufficient descent direction.  This combination of truncation and restart has been adopted in derivative-free projection methods for constrained nonlinear equations $F(x)=0$~\cite{jiang2026mbfgs, jiang2026dfcg}: the conjugate parameter is truncated at a level proportional to $\|F_k\|/\|d_{k-1}\|$ so that the direction stays bounded, and a restart direction is used whenever the truncation alone cannot guarantee sufficient descent. Those works treat a different problem class and use different line searches, but they support the view that truncation and restart are complementary devices. Inspired by this recommendation, as well as the foundational spectral scaling concepts in \cite{birgin2001} and the strict boundedness framework in \cite{jiang2024}, we propose a novel dynamic spectral parameter. Our framework is further motivated by the descent-guaranteed structures developed by Dai and Tian \cite{dai2011global} and Jiang et. al. \cite{jiang2022improved}. Crucially, the proposed parameter ensures that the sufficient descent condition is structurally satisfied, independent of the line search procedure or the specific choice of $\beta_k$. Furthermore, it remains inherently bounded whenever the momentum condition $|\beta_k| \| d_{k-1}\| \leq \rho \| g_k \|$ holds for a given $\rho > 0$. The parameter is formulated as:
\begin{equation} \label{theta}
    \theta_k = 1 + \max\left\{ 0, \; \frac{\beta_k g_k^T d_{k-1}}{\|g_k\|^2} \right\}.
\end{equation}
When the condition $|\beta_k| \| d_{k-1}\| \leq \rho \| g_k \|$ holds, applying the Cauchy--Schwarz inequality directly yields the strict bounds:
\begin{align} \label{bounded_theta}
    1 \leq \theta_k \leq 1 + \frac{|\beta_k| \|g_k\| \|d_{k-1}\|}{\|g_k\|^2} \leq 1 + \rho.
\end{align}
Specifically, when $\beta_k g_k^T d_{k-1} \leq 0$, the spectral parameter reduces to $\theta_k = 1$, effectively reverting the search direction to the classical conjugate gradient format. Conversely, when $\beta_k g_k^T d_{k-1} > 0$, the parameter dynamically scales as $\theta_k = 1 + \frac{\beta_k g_k^T d_{k-1}}{\|g_k\|^2}$.  While $\theta_k$ structurally guarantees sufficient descent, ensuring absolute direction boundedness across all iterations requires coupling this spectral framework with a robust restart mechanism. Early restart procedures reverted to the negative gradient direction every $n$ or $n+1$ iterations (where $n$ is the problem dimension) \cite{polak1969note}; however, this periodic approach becomes highly inefficient for large-scale problems. To address this, Powell \cite{powell1977} advocated for objective-driven restart criteria and noted that pure steepest-descent restarts abandon valuable second-order curvature information. Building on Powell's insight, Kou and Dai \cite{kou} introduced a three-term restart direction, which substantially improved numerical performance on ill-conditioned problems. Subsequently, Jiang et al. \cite{jiang} extended this concept to FR and DY methods using the restart direction:
\begin{align} \label{jiangrd}
    d_k = -g_k + \eta \dfrac{g_k^T p_k}{\|p_k\|^2} p_k,
\end{align}
subject to the respective conditions $|g_k^T d_{k-1}| < \mu \|g_{k-1}\|^2$ and $g_k^T d_{k-1} < -\nu g_{k-1}^T d_{k-1}$, where $0 < \mu, \nu, \eta < 1$ and $p_k \in \{g_{k-1}, d_{k-1}, y_{k-1}\}$.  Recently, Wang et al.~\cite{wang2025} proposed two composite directions, iFR and iDY, which have the same structure and differ only in the choice of $\beta_k$ and of the restart condition $\mathcal{C}_k$, the restart direction is given by \( -g_k + \eta\, \dfrac{\max\{0,\, g_k^\top p_k\}}{\|p_k\|^2}\, p_k, \) where $p_k$ is an auxiliary vector as in \eqref{jiangrd}, \( 0\le \eta < 1,\) and $\theta>1$ is a constant: iFR uses $\beta_k=\beta_k^{\mathrm{FR}}$ with $\mathcal{C}_k:\ \|g_{k-1}\|^2 \ge \theta\, \|g_k\|\, \|d_{k-1}\|$, and iDY uses $\beta_k=\beta_k^{\mathrm{DY}}$ with $\mathcal{C}_k:\ |d_{k-1}^\top y_{k-1}| \ge \theta\, \|g_k\|\, \|d_{k-1}\|$. Both composite directions guarantee sufficient descent and a uniform direction bound independent of the line search, ensuring global convergence under weak Wolfe conditions and iteration-complexity guarantees under the Armijo rule.

In this work, we integrate our dynamic spectral direction with a dual criteria restart mechanism designed to preserve the boundedness of the direction and prevent algorithmic jamming. Specifically, we enforce a \textbf{Bounding Condition} ($|\beta_k| \|d_{k-1}\| \leq \rho \|g_k\|$) to maintain the boundedness of the direction $\|d_k\| \leq \omega \|g_k\|$, alongside a \textbf{Gradient Alignment Condition} ($g_k^T g_{k-1} < r \|g_k\|^2$), it permits curvature capturing steps when consecutive gradients form obtuse angles ($g_k^T g_{k-1} \le 0$), while triggering a restart whenever acute alignment ($g_k^T g_{k-1} \ge r \|g_k\|^2$) threatens slow convergence or jamming. If either condition is violated, the algorithm abandons the spectral update and triggers a bounded momentum restart along the direction in \eqref{jiangrd}. 
The overall proposed search direction is defined as:
\begin{equation} \label{direction1}
d_k = 
\begin{cases}
    - g_k, & \text{if } k=0 ~ \text{or} ~\|p_k \| = 0,\\[2mm]
    -\theta_k g_k + \beta_k d_{k-1}, & \text{if } k\geq 1, \quad |\beta_k| \|d_{k-1}\| \leq \rho \|g_k\| \quad \text{and} \quad g_k^T g_{k-1} < r \|g_k\|^2, \\[2mm]
    -g_k + \nu \dfrac{g_k^T p_k}{\| p_k \|^2} p_k, & \text{otherwise},
\end{cases}
\end{equation}
where $0 < \nu < 1$, $\rho > 0$, $0 < r < 1$, and $p_k \in \mathbb{R}^n \setminus \{0\}$ represents an arbitrary non-zero auxiliary vector (e.g., $g_{k-1}, d_{k-1}, g_k,$ or $y_{k-1} = g_k - g_{k-1}$). The parameter $\beta_k$ can represent any classical conjugate gradient formula.

The main contributions of this work are:
\begin{itemize}
\item \textbf{Dynamic descent guarantee:} a spectral parameter $\theta_k$ that adapts to the sign of
    $\beta_k g_k^T d_{k-1}$ and gives sufficient descent independently of the line search and of
    $\beta_k$.
\item \textbf{Dual-criteria restart mechanism:} a bounding condition that enforces a uniform
    direction bound and a gradient alignment condition that prevents jamming and maximizes
    efficiency.
\item \textbf{Rigorous theoretical analysis:} sufficient descent and boundedness of the direction,
    global convergence under the weak Wolfe line search, and iteration complexity under the Armijo
    rule.
\item \textbf{Numerical evidence:} a comparison with JPLJ, iFR and KD on 139 benchmark problems
    reporting iterations, function/gradient evaluations and time, an ablation of each component and
    a sensitivity study of $\nu$, $r$, $\rho$, and an application to edge-preserving image
    restoration.
\end{itemize}

The remainder of this paper is organized as follows: Section 2 details the proposed algorithm and its structural properties. Section 3 presents the global convergence and iteration complexity analysis. Section 4 reports numerical experiments on unconstrained benchmark functions and image restoration tasks. Finally, Section 5 offers concluding remarks.		
\section{Algorithm and properties}
In this section, based on the search directions given in \ref{direction1}, we first provide a detailed presentation of the iterative steps for the HM-SCGM. We then show how the search direction of the method satisfies the sufficient descent condition and is bounded, independent of any line search. The iterative steps of the HM-SCGM is outlined in Algorithm \ref{algo:HMSCGM}	
\begin{algorithm}[t]
\SetAlgoLined
\caption{HM-SCGM Framework}
\label{algo:HMSCGM}
\KwIn{Initial point $x_0 \in \mathbb{R}^n$, parameters $\rho>0$, $0<\nu<1$, $0<r<1$, line search constants $0<\delta<\sigma<1$}
\KwOut{Approximate optimal solution $x_k$}
Compute $g_0 = \nabla f(x_0)$\;
$k\leftarrow 0$\;
\While{$\|g_k\| > \epsilon$}{
    \eIf{$k= 0$}{
        $d_0 \leftarrow -g_0$\;
    }{
        Compute $g_k = \nabla f(x_k)$\;
        Choose $\beta_k$ formula and compute $\theta_k \leftarrow 1 + \max\!\left(0, \dfrac{\beta_k g_k^\top d_{k-1}}{\|g_k\|^2}\right)$\;
        \eIf{$\bigl(|\beta_k| \cdot \|d_{k-1}\| \le \rho \|g_k\|\bigr) \wedge \bigl(g_k^\top g_{k-1} < r \|g_k\|^2\bigr)$}{
            $d_k \leftarrow -\theta_k g_k + \beta_k d_{k-1}$\;
        }{ 
            Select auxiliary vector $p_k \in \{y_{k-1}, g_{k-1}, d_{k-1}, g_k\}$\;
            \eIf{$\|p_k\| = 0$}{
                $d_k \leftarrow -g_k$\;
            }{ 
                $d_k \leftarrow -g_k + \nu \cdot \dfrac{g_k^\top p_k}{\|p_k\|^2} \cdot p_k$\;
            }
        }
    }
    Determine step length $\alpha_k$ satisfying weak Wolfe \eqref{WWL} or Armijo rule \eqref{AL}\;
    $x_{k+1} \leftarrow x_k + \alpha_k d_k$; \quad $k\leftarrow k+ 1$\;
}
\Return $x_k$\;
\end{algorithm}

 \begin{remark}
Under Algorithm \ref{algo:HMSCGM}, whenever the spectral update branch $d_k = -\theta_k g_k + \beta_k d_{k-1}$ is executed, the conjugate parameter $\beta_k$ is well-defined and free from division-by-zero breakdowns at every non-terminal iterate  under the following conditions:
\begin{itemize}
    \item The gradient alignment condition $g_k^T g_{k-1} < r \|g_k\|^2$ with $r \in (0, 1)$ guarantees that
    \begin{equation*}
        g_k^T y_{k-1} = g_k^T (g_k - g_{k-1}) = \|g_k\|^2 - g_k^T g_{k-1} > (1 - r)\|g_k\|^2 > 0.
    \end{equation*}
    This strictly prevents $g_k^T y_{k-1} = 0$ and establishes $y_{k-1} \neq 0$.
    \item By Lemma \ref{descent} (sufficient descent), $g_{k-1}^T d_{k-1} \leq -(1 - \nu)\|g_{k-1}\|^2 < 0$ holds strictly independent of the line search, ensuring $d_{k-1} \neq 0$ and guaranteeing that denominators relying on $g_{k-1}^T d_{k-1}$ (such as in $\beta_k^{\mathrm{CD}}$ and $\beta_k^{\mathrm{LS}}$) never vanish under any step-length strategy.  
    \item For formulas involving $d_{k-1}^T y_{k-1}$ in their denominators (such as $\beta_k^{\mathrm{HS}}$ and $\beta_k^{\mathrm{DY}}$), the curvature condition enforced by the weak or strong Wolfe line search \eqref{WWL}--\eqref{SWL} ($g_k^T d_{k-1} \geq \sigma g_{k-1}^T d_{k-1}$ with $\sigma \in (0, 1)$) combined with Lemma \ref{descent} yields
    \begin{equation*}
        d_{k-1}^T y_{k-1} = g_k^T d_{k-1} - g_{k-1}^T d_{k-1} \geq (\sigma - 1) g_{k-1}^T d_{k-1} \geq (1 - \sigma)(1 - \nu)\|g_{k-1}\|^2 > 0.
    \end{equation*}
\end{itemize}
Therefore, parameters such as $\beta_k^{\mathrm{FR}}$, $\beta_k^{\mathrm{PRP}}$, $\beta_k^{\mathrm{CD}}$, and $\beta_k^{\mathrm{LS}}$ are unconditionally non-singular at non-terminal iterates regardless of the line search employed, whereas parameters relying on $d_{k-1}^T y_{k-1}$ (namely $\beta_k^{\mathrm{HS}}$ and $\beta_k^{\mathrm{DY}}$) are guaranteed to remain well-defined provided that a Wolfe-type line search is used.
\end{remark} 

		The following two lemmas establish that the formulated direction $d_k$ strictly guarantees sufficient descent and is  bounded.	
		\begin{lemma} \label{descent}
			The search direction $d_k$ formulated in equation \eqref{direction1} satisfies the sufficient descent condition independent of any specific line search; formally, $g_k^T d_k \leq - \gamma \|g_k\|^2$, where \( \gamma= 1-\nu\).
		\end{lemma}
		
		\begin{proof}
			For $m=0$, $g_0^T d_0 = -\|g_0\|^2 \leq -(1-\nu)\|g_0\|^2$ holds trivially.
			For $k\geq 1$, if \( |\beta_k| \|d_{k-1}\| \leq \rho \|g_k\| ~~ \text{and} ~~ g_k^T g_{k-1} < r \|g_k\|^2\), taking the inner product yields:
			\begin{align*} 
				g_k^T d_k &= -\theta_k \| g_k \|^2 + \beta_k g_k^T d_{k-1} \nonumber \\
				&= -\left(1 + \max\left\{0, \frac{\beta_k g_k^T d_{k-1}}{\|g_k\|^2}\right\}\right) \|g_k\|^2 + \beta_k g_k^T d_{k-1}. \label{proof1}
			\end{align*}
			If $\beta_k g_k^T d_{k-1} \leq 0$, the maximum term vanishes, leaving $g_k^T d_k = -\|g_k\|^2 + \beta_k g_k^T d_{k-1} \leq -\|g_k\|^2$.
			If $\beta_k g_k^T d_{k-1} > 0$, the equation simplifies to $g_k^T d_k = -\|g_k\|^2 - \beta_k g_k^T d_{k-1} + \beta_k g_k^T d_{k-1} = -\|g_k\|^2$.
			
			Otherwise: 	Applying the Cauchy-Schwarz inequality restricts $(g_k^T p_k)^2 \leq \|g_k\|^2 \|p_k\|^2$. Therefore,
			\begin{align*} 
				g_k^T d_k &= g_k^T \left( -g_k + \nu \frac{g_k^T p_k}{\|p_k\|^2} p_k \right)  \\
				 &= -\|g_k\|^2 + \nu \frac{(g_k^T p_k)^2}{\|p_k\|^2}  \\
				&\leq -\|g_k\|^2 + \nu \|g_k\|^2  \\ 
				&= -(1-\nu)\|g_k\|^2. 
			\end{align*}
			Since $0 < \nu < 1$, by defining \( \gamma =1-\nu \) both branches rigorously ensure $g_k^T d_k \leq -\gamma \|g_k\|^2$.
		\end{proof}

		\begin{lemma} \label{bound}
			The search direction $d_k$ defined in \eqref{direction1} is bounded, i.e.,  $\| d_k \| \leq \kappa \| g_k \|$, where the constant $\kappa = \max\{1 + 2\rho, 1 + \nu\}$.
		\end{lemma}
		
		\begin{proof}
			If $m=0$, $\|d_0\| = \|g_0\| \leq \kappa \|g_0\|$. \\
			 For \( k\geq 1 , \) if \( |\beta_k| \|d_{k-1}\| \leq \rho \|g_k\| ~~ \text{and} ~~ g_k^T g_{k-1} < r \|g_k\|^2\). Applying the triangle inequality and using \eqref{bounded_theta}:
			\begin{align*} 
				\| d_k \| &= \| -\theta_k g_k + \beta_k d_{k-1} \|  \\
				&\leq \theta_k \| g_k \| + | \beta_k|  \| d_{k-1} \|  \\
				&\leq (1+ \rho)\| g_k \| + \rho \| g_{k} \| = (1+2\rho)\|g_k\|. 
			\end{align*}
			If the restart condition evaluates to true, applying the triangle and Cauchy-Schwarz inequalities yields:
			\begin{align*} 
				\| d_k \| &= \left\| -g_k + \nu \frac{g_k^T p_k}{\|p_k\|^2} p_k \right\|  \\
				&\leq \| g_k \| + \nu \frac{|g_k^T p_k|}{\|p_k\|^2} \|p_k\| \\
				&\leq \| g_k \| + \nu \|g_k\| = (1+\nu)\|g_k\|. 
			\end{align*}
			By defining $\kappa = \max\{1+2\rho, 1+\nu\}$, then $\|d_k\| \leq \kappa \|g_k\|$ is verified entirely.
		\end{proof}

		\section{Global Convergence} \label{sec:convergence}
		In this section, we present the global convergence of HM-SCGM method, by using the weak Wolfe line search to determine the step length. Before starting the analysis , we need the following assumptions for the objective functions.\\

\noindent\textbf{Assumption 1.} The function $f$ is bounded below on $\mathbb{R}^n$ by a constant $f_{\mathrm{low}}$, and the level set $\mathcal{L}=\{x\in\mathbb{R}^n:\ f(x)\le f(x_0)\}$ is bounded.

\medskip
\noindent\textbf{Assumption 2.} The function $f$ is continuously differentiable on an open convex set $N$ containing $\{x\in\mathbb{R}^n:\ \operatorname{dist}(x,\mathcal{L})\le\kappa G\}$, where $G=\max_{x\in\mathcal{L}}\|g(x)\|$ and $\kappa$ is the constant of Lemma~\ref{bound}, and its gradient $g=\nabla f$ is Lipschitz continuous on $N$ with constant $L>0$, i.e.,
\[
\|g(x)-g(y)\|\le L\|x-y\|,\qquad \forall\,x,y\in N.
\]

		The following lemma gives the well  known Zoutendijk conditions \cite{zoutendijk1970}.
		\begin{lemma} \label{lemma1}
			Suppose that $ x_0$  is a starting point for which assumption 1 is satisfied. Consider any method of the form $x_{k+1} = x_k + \alpha_k d_k,$ where $d_k$ is a descent direction and $\alpha_k$ satisfies the standard Wolfe conditions, then we have 
			\begin{equation*}
				\underset{ k\geq 0 }{\sum}  \frac{(g_{k}^T d_k)^2}{ \Vert d_k \Vert^2} < \infty .
			\end{equation*}
			Furthermore, if sufficient descent condition $(g_{k}^T d_k \leq - c \Vert g_k \Vert^2 ~~~ c>0)$ is satisfied, then
			\begin{equation*}
				\underset{ k\geq 0 }{\sum}  \frac{ \Vert g_{k} \Vert ^4}{ \Vert d_k \Vert^2} < \infty .
			\end{equation*}
		\end{lemma}
		
		\begin{theorem}
			Suppose assumptions 1 and 2 hold and the sequence $\{x_k\}$ is generated by Algorithm 1 using the weak Wolfe line search. Then,
			$$\lim_{k \to \infty} \| g_k \| = 0.$$
		\end{theorem}
		
		\begin{proof}
			
			From lemma \eqref{bound}, we have \( \| d_k \| \leq \kappa \| g_k \|, \) which implies, \(  \| d_k \|^2  \leq  \kappa^2 \| g_k  \|^2   \) which implies \( 1 \leq \frac{\kappa^2 \| g_k  \|^2  }{\| d_k \|^2}, \) multiplying through by \( \| g_k \|^2 ,\) ~we have \(  \frac{1}{ \kappa^2}\| g_k \|^2  \leq \frac{ \| g_k  \|^4  }{\| d_k \|^2}, \) therefore, \(  \frac{1}{ \kappa^2} \sum_{k=0}^{\infty} \| g_k \|^2  \leq \sum_{k=0}^{\infty} \frac{ \| g_k  \|^4  }{\| d_k \|^2}, \)  this together with  \(   \sum_{k=0}^{\infty} \frac{ \| g_k  \|^4  }{\| d_k \|^2} < \infty \) stated in Lemma \ref{lemma1}  implies  \(   \sum_{k=0}^{\infty} \| g_k \|^2 < \infty,\) thus, \( \underset{k \to \infty }\lim \| g_k \| = 0. \)
		\end{proof}

\subsection{Iteration Complexity Analysis}

In this subsection, we prove the iteration complexity of the proposed method (HM-SCGM) when the step size $\alpha_k$ is determined using the Armijo line search, that is, $\alpha_k=\tau^{j_k}$, where $j_k\ge 0$ is the smallest integer satisfying \eqref{AL}. Let $\gamma=1-\nu$ and $\kappa=\max\{1+2\rho,\,1+\nu\}$ be the constants of Lemmas~\ref{descent} and~\ref{bound}.

		The following lemma establishes a lower bound for the step size generated by the Armijo procedure.
		
		\begin{lemma} \label{lemma_step_lower}
			Suppose Assumptions 1 and 2 are satisfied. Let $\{x_k\}$ be the sequence generated by the proposed algorithms using the Armijo line search and let $g_k\neq0$. Then, the step size $\alpha_k$ satisfies:
			\begin{equation} \label{alpha_lower_bound}
				\alpha_k \geq \min \left\{ \gamma^2, \quad \frac{(1 - \delta)\tau \gamma}{L}  \right\} \frac{\|g_k\|^2}{\|d_k\|^2}.
			\end{equation}
			
		\end{lemma}
		
		\begin{proof}
			We consider two possible cases for the step size $\alpha_k$.
			
			\textbf{Case I:} Assume $\alpha_k = 1$. From lemma \ref{descent}, we know that $-g_k^T d_k \geq \gamma \|g_k\|^2$. By the Cauchy-Schwarz inequality, $\|g_k\| \|d_k\| \geq -g_k^T d_k \geq \gamma \|g_k\|^2$, which implies $\|d_k\| \geq \gamma \|g_k\|$. Consequently, $ \alpha_k \ge \gamma^2 \frac{\|g_k\|^2}{\|d_k\|^2}$. Thus, the inequality \eqref{alpha_lower_bound} holds trivially.
			
			\textbf{Case II:} Assume $\alpha_k \neq 1$. This implies that  $\bar{\alpha} = \tau^{-1} \alpha_k$ failed to satisfy the Armijo condition \eqref{AL}. Therefore, we have:
			\begin{equation} \label{armijo_fail}
				f(x_k + \bar{\alpha} d_k) - f(x_k) > \delta \bar{\alpha} g_k^T d_k.
			\end{equation}
			By the Mean Value Theorem, there exists a scalar $\xi_k \in (0, 1)$ such that:
			\begin{equation} \label{mvt_step}
				f(x_k + \bar{\alpha} d_k) - f(x_k) = \bar{\alpha} g(x_k + \xi_k \bar{\alpha} d_k)^T d_k.
			\end{equation}
			Using Assumption 2 (Lipschitz continuity) and the Cauchy-Schwarz inequality, we can bound the term on the right-hand side:
			\begin{align}
				g(x_k + \xi_k \bar{\alpha} d_k)^T d_k &= g_k^T d_k + \left( g(x_k + \xi_k \bar{\alpha} d_k) - g_k \right)^T d_k \nonumber \\
				&\leq g_k^T d_k + \| g(x_k + \xi_k \bar{\alpha} d_k) - g_k \| \|d_k\| \nonumber \\
				&\leq g_k^T d_k + L \xi_k \bar{\alpha} \|d_k\|^2 \nonumber \\
				&< g_k^T d_k + L \bar{\alpha} \|d_k\|^2. \label{lipschitz_bound}
			\end{align}
			Substituting \eqref{mvt_step} and \eqref{lipschitz_bound} into \eqref{armijo_fail}, we obtain:
			\(
			\delta \bar{\alpha} g_k^T d_k < \bar{\alpha} (g_k^T d_k + L \bar{\alpha} \|d_k\|^2).
			\)
			Rearranging terms:
			\(
			(\delta - 1) g_k^T d_k < L \bar{\alpha} \|d_k\|^2.
			\)
			Since $g_k^T d_k \leq -\gamma \|g_k\|^2 < 0$, we can isolate $\bar{\alpha}$:
			\[
			\bar{\alpha} > \frac{(\delta - 1) g_k^T d_k}{L \|d_k\|^2} = \frac{(1 - \delta) (-g_k^T d_k)}{L \|d_k\|^2} \geq \frac{(1 - \delta) \gamma \|g_k\|^2}{L \|d_k\|^2}.
			\]
			Recalling that $\alpha_k = \tau \bar{\alpha}$, we get:
			\[
			\alpha_k > \frac{(1 - \delta) \tau \gamma}{L} \frac{\|g_k\|^2}{\|d_k\|^2}.
			\]
			Combining the result from both cases, the result follows.
		\end{proof}
		
		The next lemma establishes a lower bound on the function value reduction at each iteration and places a limit on the maximum number of backtracking steps.

		\begin{lemma} \label{lemma_decrease}
			Suppose Assumptions 1 and 2 hold. Let $\bar{j}$ be an integer defined as:
			\begin{equation} \label{max_backtrack}
				\bar{j} = \max \left\{ 0, \left\lfloor \log_\tau \left( \frac{(1 - \delta)\gamma}{L \kappa^2} \right) \right\rfloor \right\}.
			\end{equation}
			and \( \{ x_k \} \) be a sequence generated by HM-SCGM. When utilizing the Armijo line search \eqref{AL}, the number of backtracking reductions at iteration $k$ satisfies $j_k\le\bar{j} + 1$. Furthermore, the decrease in the objective function satisfies:
			\begin{equation} \label{func_decrease_bound}
				f(x_k) - f(x_{k+1}) \geq \Upsilon \|g_k\|^2,
			\end{equation}
			where the constant $\Upsilon$ is given by:
			\[
			\Upsilon = \delta \min \left\{ \gamma, \, \frac{(1 - \delta) \tau \gamma^2}{L \kappa^2} \right\}.
			\]
		\end{lemma}
		
		\begin{proof}
			We analyze two cases as follows.\\
			\textbf{Case I:} If $\alpha_k = 1$, then \( \alpha_k = \tau^{j_k}=1, \) which implies \(j_k=0,\) which satisfies the bound $\bar{j} + 1$. From \eqref{AL} and lemma \ref{descent}:
			\[
			f(x_k) - f(x_{k+1}) \geq -\delta g_k^T d_k \geq \delta \gamma \|g_k\|^2,
			\]
			which implies \eqref{func_decrease_bound} holds.
			
			\textbf{Case II:} If $\alpha_k \neq 1$, assume Armijo line search is satisfied with  $\alpha_k = \tau^{j_k}$ for some $j_k \in  \mathbb{N}$. The failure of the step $\tau^{j_k - 1}$ implies, via the derivation in lemma \ref{lemma_step_lower} and lemma \ref{bound} that:
			\[
			\tau^{j_k - 1} = 	\alpha_k\tau^{- 1} > \frac{(1 - \delta)\gamma}{L} \frac{\|g_k\|^2}{\|d_k\|^2} \geq \frac{(1 - \delta)\gamma}{L \kappa^2}.
			\]
			Taking the logarithm with base $\tau$ ($0<\tau<1$) we have :
			\[
			j_k - 1 < \log_\tau \left( \frac{(1 - \delta)\gamma}{L \kappa^2} \right).
			\]
			Since $j_k-1$ is an integer, $j_k-1\le\lfloor\log_\tau\big(\frac{(1 - \delta)\gamma}{L \kappa^2}\big)\rfloor\le\bar{j}$, that is, $j_k\le\bar{j}+1$. Moreover,
			\[
			\alpha_k =\tau\,\tau^{j_k-1}> \frac{(1 - \delta) \tau \gamma }{L \kappa^2}.
			\]
			Substituting this into the Armijo condition:
			\[
			f(x_k) - f(x_{k+1}) \geq - \delta \alpha_k g_k^T d_k \geq \delta \left( \frac{(1 - \delta) \tau \gamma}{L \kappa^2} \right) (\gamma \|g_k\|^2) = \frac{\delta (1 - \delta) \tau \gamma^2}{L \kappa^2} \|g_k\|^2.
			\]
			Defining $\Upsilon$ as the minimum of the coefficients from both cases completes the proof.
		\end{proof}
		
		We now present the main complexity theorem, which provides an upper bound on the number of iterations required to reach an $\epsilon$-stationary point.
		
		\begin{theorem} \label{thm_iter_complexity}
			Suppose Assumptions 1 and 2 hold. Let $\{x_k\}$ be the sequence generated by HM-SCGM with \( \alpha_k \) determined using Armijo line search \eqref{AL}. The maximum number of iterations $k$ such that $\|g_k\| > \epsilon$ is bounded by:
			\begin{equation} \label{iter_bound}
				\Lambda_\epsilon = \left\lfloor \frac{f(x_0) -  f_\text{low}}{\Upsilon \epsilon^2} \right\rfloor,
			\end{equation}
			where \( f_\text{low} \) is a lower bound of $f$ on the level set.
		\end{theorem}
		
		\begin{proof}
			Let $\Lambda$ be the total number of iterations performed while $\|g_k\| > \epsilon$. From Lemma \ref{lemma_decrease}, we have:
			\[
			f(x_k) - f(x_{k+1}) \geq \Upsilon \|g_k\|^2 > \Upsilon \epsilon^2.
			\]
			Summing this inequality from $k=0$ to $\Lambda - 1$:
			\[
			f(x_0) - f_\text{low} \geq f(x_0) - f(x_\Lambda) = \sum_{k=0}^{\Lambda - 1} (f(x_k) - f(x_{k+1})) > \Lambda \Upsilon \epsilon^2.
			\]
			Rearranging for $\Lambda$ yields $\Lambda < \frac{f(x_0) -  f_\text{low}}{\Upsilon \epsilon^2}$. Since $\Lambda$ must be an integer, the bound \eqref{iter_bound} follows.
		\end{proof}
		
		Finally, by combining theorem \ref{thm_iter_complexity} with lemma \ref{lemma_decrease}, we establish the total complexity in terms of function evaluations.
		
		\begin{theorem} \label{thm_total_complexity}
			Under the conditions of Theorem \ref{thm_iter_complexity}, the total number of objective-function evaluations (line-search trials, including $f(x_0)$) required to satisfy the stopping criterion $\|g_k\| \leq \epsilon$ is bounded by $(\bar{j} + 2) \Lambda_\epsilon+1$, and the number of gradient evaluations by $\Lambda_\epsilon+1$. Furthermore, we conclude that:
			\[
			\lim_{k \to \infty} \|g_k\| = 0.
			\]
		\end{theorem}
		
		\begin{proof}
			By Lemma \ref{lemma_decrease}, iteration $k$ tests the trial steps $\tau^0,\dots,\tau^{j_k}$ with $j_k\le\bar{j}+1$, that is, at most $\bar{j}+2$ objective evaluations. With at most $\Lambda_\epsilon$ iterations (Theorem \ref{thm_iter_complexity}) and the evaluation of $f(x_0)$, this gives the first bound; one gradient is computed at each accepted point, in addition to $g_0$, which gives the second. Finally, summing \eqref{func_decrease_bound} over $k=0,\dots,N-1$ gives $\Upsilon\sum_{k=0}^{N-1}\|g_k\|^2\le f(x_0)-f_\text{low}$ for every $N$. Hence $\sum_{k\ge0}\|g_k\|^2<\infty$, and $\|g_k\|\to0$.
		\end{proof}

        \section{Numerical Results}
       We compare the proposed framework with recent methods on benchmark unconstrained problems
(Section~\ref{subsec:unc}) and on salt-and-pepper image restoration
(Section~\ref{subsec:image_restoration}). The codes, the test inventory and the case-level results
are provided as supplementary material.

\subsection{Unconstrained optimization problems}\label{subsec:unc}
\paragraph{Methods.} \textbf{HMfr}, \textbf{HMdy}, \textbf{HMprp} and \textbf{HMhs} denote the
direction \eqref{direction1} with $\beta_k=\beta_k^{\rm FR},\beta_k^{\rm DY},\beta_k^{\rm
PRP},\beta_k^{\rm HS}$, respectively (the four classical parameters of Section~1), and with the
auxiliary vector $p_k=y_{k-1}$ in all four. A comparison of $p_k\in\{y_{k-1},g_{k-1},g_k,d_{k-1}\}$
with $\beta_k^{\rm FR}$ on the same problems gave almost identical results (99, 99, 98 and 99
problems solved) and is not reported. The parameters $\rho=50$, $\nu=0.05$, $r=0.4$ were fixed
before the experiments and not tuned. The competitors are JPLJ \cite{jiang2024} ($\beta_k^{\rm FR}$,
$p_k=d_{k-1}$, $\rho=50$, $\mu=0.4$, $\eta=0.5$, $\xi=0.04$), iFR \cite{wang2025} (variant iFR-3:
$p_k=d_{k-1}$, $\theta=1.5$, $\eta=0.03$) and KD \cite{kou} (Algorithm 3.1(i) with
$\tau_k=s_{k-1}^\top y_{k-1}/\|s_{k-1}\|^2$, $\sigma=0.5$, $\eta=0.1$). All methods use the same
line search, stopping rule and code base; the improved Wolfe line search and the dynamic restart of
the original KD are therefore not used. HMfr is compared with JPLJ, iFR and KD, and then HMfr, HMdy,
HMprp, HMhs are compared with each other; an ablation and a sensitivity study of HMfr follow.

\paragraph{Test set and protocol.} The test set consists of 140 problems of the collection of Andrei
\cite{andrei2008unconstrained} and of the CUTE collection, with dimensions from $2$ to $50{,}000$ and fixed
starting points (Supplementary Table~S1); problem 57 repeats problem 56 and is not used, which
leaves 139 problems. The gradient of every problem was checked against finite differences of the
objective. The step length satisfies the weak Wolfe conditions \eqref{WWL} with $\delta=10^{-4}$,
$\sigma=0.1$ and first trial step $1$; the step is expanded by
$\alpha\leftarrow0.5\alpha+0.5\alpha_{\max}$ with $\alpha_{\max}=10$ (at most 50 expansions) and
then bracketed by bisection (at most 100 bisections) \cite{nocedal1999numerical}. If a cap is
reached, the last trial step is accepted and counted as a \emph{non-Wolfe step}; a trial point at
which $f$ or $g$ is not finite is treated as violating sufficient decrease. A run is
\emph{successful} if $\|g_k\|\le10^{-6}$; it fails if 1000 iterations are reached, if $f$ or $g$
becomes non-finite, or if the iteration stalls ($x_{k+1}=x_k$ in floating point). Every call of a
test function returns $f$ and $g$ together, so one evaluation counts as one function and one
gradient evaluation (NF $=$ NG); all line-search trials and the evaluation at $x_0$ are counted,
while $f(x_k)$ and $g(x_k)$ are re-used. CPU time is the median of five repeated runs for runs
shorter than one second. All experiments were run in MATLAB R2026a on a desktop with an Intel Core
i9-12900K processor (3.19~GHz), 32~GB RAM and Windows 11.

\paragraph{Performance profiles.} We use the profiles of Dolan and Mor\'e \cite{dolan2002} for the
iterations, the function (= gradient) evaluations and the CPU time. With $t_{p,s}$ the metric of
solver $s$ on problem $p$, $r_{p,s}=t_{p,s}/\min_{s'}t_{p,s'}$ over the solvers that solved $p$, and
$r_{p,s}=+\infty$ if $s$ failed, $\rho_s(\tau)=|\{p:r_{p,s}\le\tau\}|/n_p$ is drawn against $\tau$
on a $\log_2$ axis. No finite penalty is used, so the final value of $\rho_s$ is the fraction of the
$n_p$ problems that $s$ solves; $n_p$ counts the problems solved by at least one solver of the block
(the others are dropped from the profile but counted as failures in
Table~\ref{tab:unconstrained_summary}). Of the 139 problems, 32 are solved by none of the 26
variants considered here: for some of them the decrease of $f$ cannot be resolved before
$\|g_k\|\le10^{-6}$ is reached (Diag1, Diag3, Diag9, Hager, EPenlty, \dots), and Diag7, Diag8 and
HIMMELBH are unbounded below.

\begin{figure}[H]
\centering
\includegraphics[width=\linewidth]{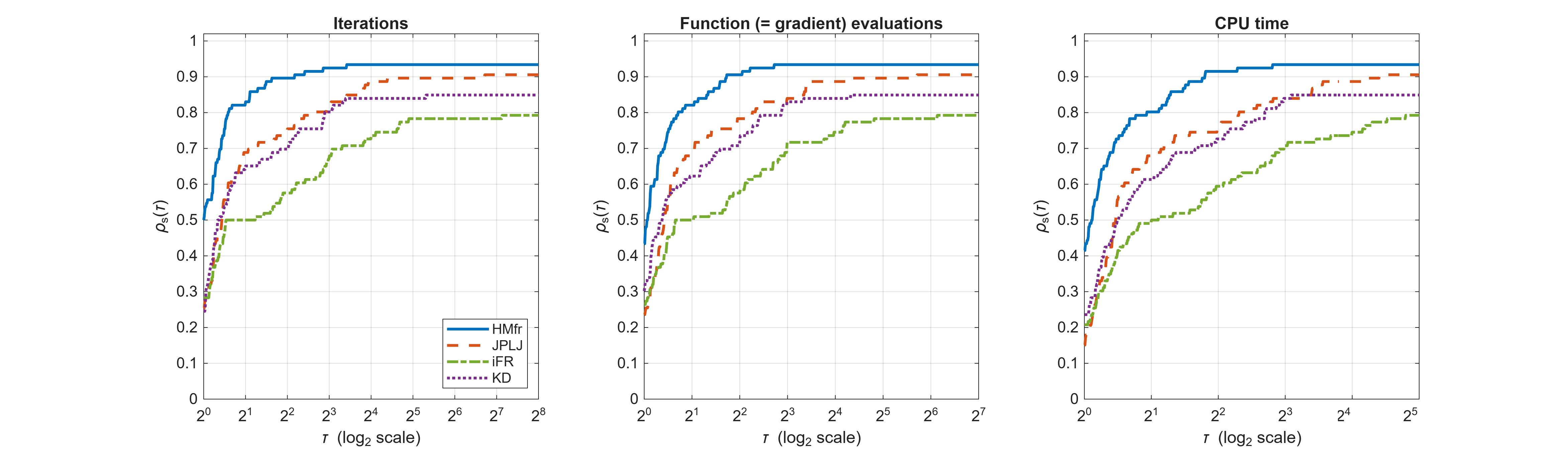}
\caption{Performance profiles of HMfr, JPLJ, iFR and KD ($n_p=106$).}
\label{fig:profiles_groupB}
\end{figure}
\begin{figure}[H]
\centering
\includegraphics[width=\linewidth]{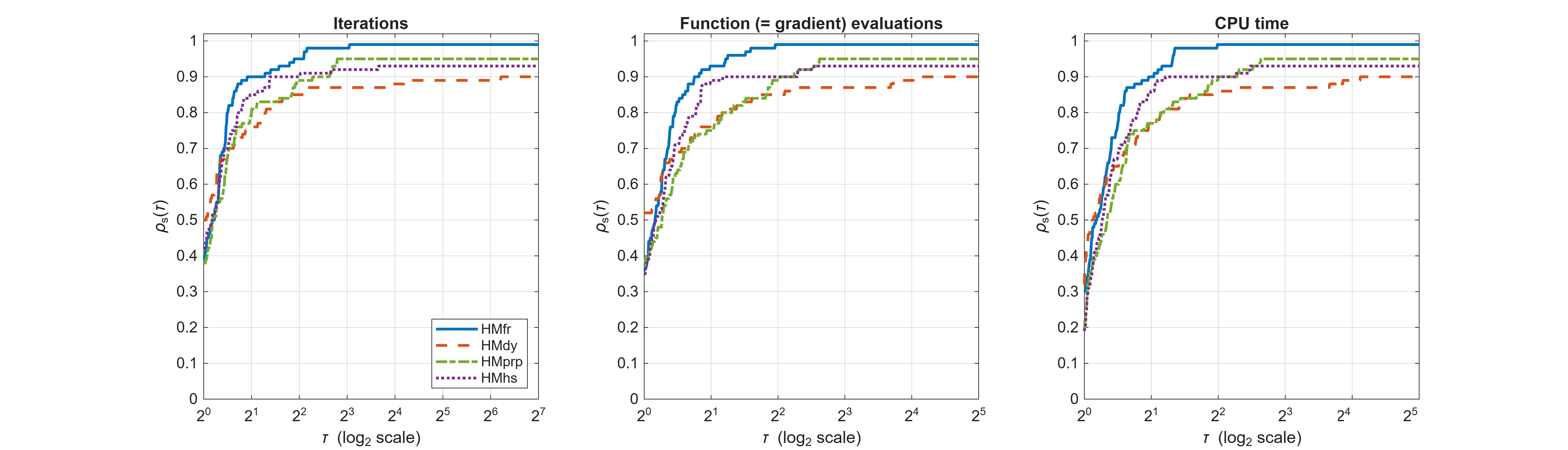}
\caption{Performance profiles for the choice of $\beta_k$: HMfr, HMdy, HMprp, HMhs ($n_p=100$).}
\label{fig:profiles_groupC}
\end{figure}

\begin{table}[t]
\centering
\caption{Unconstrained problems (139 problems). Solved: number of problems with
$\|g_k\|\le10^{-6}$. Mean Itr and Mean NF: mean number of iterations and of function (= gradient)
evaluations over the problems solved by \emph{all} variants of the block. Rst: restart iterations
(for JPLJ, iFR and KD: truncation/restart directions) as a percentage of all iterations of the
solved problems.}
\label{tab:unconstrained_summary}
\setlength{\tabcolsep}{5pt}
\begin{tabular}{lrrrr}
\toprule
Method & Solved & Mean Itr & Mean NF & Rst (\%)\\
\midrule
\multicolumn{5}{l}{\textit{Comparison with recent methods} ($n_p=106$; 71 solved by all)}\\
HMfr & 99 & 32.4 & 244.6 & 8.5\\
JPLJ & 96 & 61.4 & 279.6 & 64.9\\
iFR & 84 & 105.0 & 512.5 & 68.4\\
KD & 90 & 77.3 & 452.8 & 65.4\\
\midrule
\multicolumn{5}{l}{\textit{Choice of $\beta_k$} ($n_p=100$; 85 solved by all)}\\
HMfr & 99 & 58.4 & 556.0 & 8.5\\
HMdy & 90 & 100.9 & 767.0 & 1.9\\
HMprp & 95 & 68.4 & 592.4 & 17.2\\
HMhs & 93 & 63.5 & 716.0 & 6.2\\
\bottomrule
\end{tabular}
\end{table}

\paragraph{Comparison with JPLJ, iFR and KD (Figure~\ref{fig:profiles_groupB},
Table~\ref{tab:unconstrained_summary}).} HMfr solves 99 of the 139 problems, JPLJ 96, KD 90 and iFR
84. On the 71 problems solved by all four, HMfr needs on average 32.4 iterations and 245
evaluations, JPLJ 61.4 and 280, KD 77.3 and 453, iFR 105.0 and 513. HMfr has the highest curve over
the whole range of $\tau$ for the three metrics; the fraction of problems on which it is best is
$0.50$ (iterations), $0.43$ (evaluations) and $0.42$ (time), against at most $0.28$, $0.30$ and
$0.24$ for the others. Counted problem by problem on the problems solved by both methods, HMfr needs
fewer iterations than JPLJ on 51 of 91 (more on 30), fewer than iFR on 42 of 82 (more on 26) and
fewer than KD on 47 of 89 (more on 32); for evaluations the numbers are 53 against 28 (JPLJ), 45
against 28 (iFR) and 41 against 40 (KD), i.e.\ against KD there is no difference in evaluations, and
the advantage of HMfr lies in robustness and in the number of iterations. The advantage is not
uniform: JPLJ solves five problems that HMfr does not (Emaratos with $n=30$, QUARTC, QUARTICM with
$n=10^4$ and $5\cdot10^4$, and FLETCHCR with $n=50{,}000$), iFR two and KD one. The failures of iFR
are mostly due to the iteration limit (21 of 22), in line with its frequent restarts: the
restart/truncation direction is used in $68\%$ (iFR), $65\%$ (KD) and $65\%$ (JPLJ) of the
iterations, but only in $8.5\%$ for HMfr, so that its spectral direction
$-\theta_kg_k+\beta_kd_{k-1}$ is used in about 91\% of the iterations. Non-Wolfe steps occurred in
$1.7\%$ of the iterations of the solved problems for HMfr (149 steps in 12 of 99 runs), $5.4\%$ for
JPLJ, $0.6\%$ for KD and $0.3\%$ for iFR; the convergence theory does not cover these iterations.

\paragraph{Choice of $\beta_k$ (Figure~\ref{fig:profiles_groupC}).} Wrapped in the framework, FR,
DY, PRP and HS solve 99, 90, 95 and 93 problems. HMdy is best on the largest fraction of problems at
$\tau=1$ in evaluations ($0.52$ against $0.36$ for HMfr) but fails more often (8 iteration-limit
failures), whereas HMfr has the highest curve for $\tau\ge2$ and the lowest means (58.4 iterations,
556 evaluations on the 85 common problems; HMprp 68.4 and 592, HMhs 63.5 and 716, HMdy 100.9 and
767). Zero denominators of HS and DY never occurred in the successful runs. The framework therefore
makes the four classical parameters usable with global convergence guarantees, FR being the most
robust choice in our experiments.

\paragraph{Ablation and sensitivity (Table~\ref{tab:ablation_sensitivity}).} \emph{Alignment test.}
Without $g_k^\top g_{k-1}<r\|g_k\|^2$ the restarts almost disappear ($0.7\%$ of the iterations
instead of $8.5\%$) and the mean numbers of iterations and evaluations on the 94 problems solved by
all four variants rise from $79.1$ to $103.8$ and from $734$ to $958$, while the number of solved
problems is about the same (100 against 99 of 104): the test is not needed for descent, but it is
the main source of the efficiency gain. \emph{Spectral scaling.} With $\theta_k=1$ the iterations
are almost unchanged ($81.6$) but the evaluations increase from $734$ to $865$ and the restart share
rises to $19.6\%$; the scaling yields a modest gain. \emph{Bounding test.} Removing
$|\beta_k|\|d_{k-1}\|\le\rho\|g_k\|$ does not change robustness (99 against 99 problems solved) and
does not worsen the means ($70.4$ iterations, $701$ evaluations): with $\rho=50$ it is rarely
active, and its role is to guarantee the uniform bound $\|d_k\|\le\kappa\|g_k\|$ used in the
analysis, not to improve the efficiency. \emph{Sensitivity.} The method is insensitive to
$\nu\in[0.01,0.5]$ (99--101 of 101 problems solved, mean iterations 75.6--84.5) and to $\rho\ge50$
(identical results for $\rho=50,100,1000$), whereas $\rho\le10$ is harmful (93, 90 and 82 of 101
problems solved for $\rho=10,5,1$) because the bounding test then forces restarts (34\% of the
iterations for $\rho=1$). For $r$, the values $0.1$, $0.2$, $0.4$ solve 98, 98, 99 of 99 problems;
larger values ($0.6$, $0.8$) solve 96 and 95 problems and need slightly fewer iterations on the
others ($66.4$, $66.0$ against $66.5$ for $r=0.4$ and $71.4$ for $r=0.1$).

\begin{table}[t]
\centering
\caption{Ablation and sensitivity of HMfr (same conventions as
Table~\ref{tab:unconstrained_summary}; one parameter is changed at a time, the others are
$\nu=0.05$, $r=0.4$, $\rho=50$).}
\label{tab:ablation_sensitivity}
\setlength{\tabcolsep}{5pt}
\begin{tabular}{lrrrr}
\toprule
Variant & Solved & Mean Itr & Mean NF & Rst (\%)\\
\midrule
\multicolumn{5}{l}{\textit{Ablation} ($n_p=104$; 94 solved by all)}\\
HMfr & 99 & 79.1 & 734.1 & 8.5\\
no spectral scaling ($\theta_k=1$) & 98 & 81.6 & 865.0 & 19.6\\
no alignment test & 100 & 103.8 & 958.1 & 0.7\\
no bounding test & 99 & 70.4 & 701.4 & 8.6\\
\midrule
\multicolumn{5}{l}{\textit{Sensitivity to $\nu$} ($n_p=101$; 96 solved by all)}\\
$\nu=0.01$ & 100 & 79.0 & 766.6 & 8.3\\
$\nu=0.05$ (base) & 99 & 80.4 & 752.5 & 8.5\\
$\nu=0.1$ & 101 & 78.6 & 780.3 & 8.3\\
$\nu=0.3$ & 99 & 84.5 & 834.0 & 8.3\\
$\nu=0.5$ & 100 & 75.6 & 807.1 & 9.2\\
\midrule
\multicolumn{5}{l}{\textit{Sensitivity to $r$} ($n_p=99$; 95 solved by all)}\\
$r=0.1$ & 98 & 71.4 & 658.6 & 10.6\\
$r=0.2$ & 98 & 71.5 & 794.8 & 10.9\\
$r=0.4$ (base) & 99 & 66.5 & 577.7 & 8.5\\
$r=0.6$ & 96 & 66.4 & 565.2 & 6.8\\
$r=0.8$ & 95 & 66.0 & 542.5 & 5.5\\
\midrule
\multicolumn{5}{l}{\textit{Sensitivity to $\rho$} ($n_p=101$; 81 solved by all)}\\
$\rho=1$ & 82 & 92.6 & 767.7 & 34.3\\
$\rho=5$ & 90 & 43.1 & 346.0 & 9.8\\
$\rho=10$ & 93 & 41.4 & 333.3 & 8.6\\
$\rho=50$ (base) & 99 & 41.8 & 336.4 & 8.5\\
$\rho=100$ & 99 & 41.8 & 336.4 & 8.7\\
$\rho=1000$ & 99 & 41.8 & 336.4 & 8.6\\
\bottomrule
\end{tabular}
\end{table}

\subsection{Image restoration}\label{subsec:image_restoration}

We compare HMfr with iFR~\cite{wang2025} and JPLJ~\cite{jiang2024} on the removal of salt-and-pepper
noise. Following~\cite{chan2005}, an adaptive median filter first detects the set $\mathcal{N}$ of
pixels that are likely to be corrupted (the window half-width is increased from $1$ in steps of $2$
up to $5$, $7$, $15$ and $25$ for noise densities of $30\%$, $50\%$, $70\%$ and $90\%$,
respectively). The intensities of these pixels are then recovered by minimizing
\begin{equation}\label{eq:F_alpha}
F_\alpha(u)=\sum_{(i,j)\in\mathcal{N}}\Bigl(2\sum_{(m,n)\in\mathcal{V}_{i,j}\setminus\mathcal{N}}\varphi_\alpha(u_{i,j}-y_{m,n})+\sum_{(m,n)\in\mathcal{V}_{i,j}\cap\mathcal{N}}\varphi_\alpha(u_{i,j}-u_{m,n})\Bigr),
\end{equation}
where $y$ is the noisy image, $\mathcal{V}_{i,j}=\{(i,j\pm1),(i\pm1,j)\}$ and
$\varphi_\alpha(t)=\sqrt{t^2+\alpha}$ with $\alpha=100$. A pair of neighbouring pixels that both
belong to $\mathcal{N}$ appears twice in~\eqref{eq:F_alpha}, which is taken into account in the
gradient. The function $F_\alpha$ is convex and bounded below, its gradient is Lipschitz continuous
(the Hessian norm is bounded by $16\,\alpha^{-1/2}$), and its level sets are bounded, because
$\varphi_\alpha(t)\ge|t|$ and every connected cluster of pixels of $\mathcal{N}$ is adjacent to a
pixel outside $\mathcal{N}$ (the padding frame around the image included). Hence Assumption~1 holds
and the results of Section~\ref{sec:convergence} apply.

\paragraph{Setting.}
The test images are Lena, Hill, Man and Boat ($512\times512$, 8-bit grey scale), corrupted by
salt-and-pepper noise of density $30\%$, $50\%$, $70\%$ and $90\%$ (one realization per case, fixed
seed), which gives 16 test cases. Phase~I is executed once per case and shared by the three methods.
The weak Wolfe conditions use $\delta=0.01$ and $\sigma=0.1$, with at most eleven trial steps per
iteration; the first trial step is $1/\|g_0\|$ and later ones are
$\alpha_{k-1}g_{k-1}^{\top}d_{k-1}/g_k^{\top}d_k$. The algorithms stop when
$|F_\alpha(u_{k+1})-F_\alpha(u_k)|<10^{-4}|F_\alpha(u_{k+1})|$ or after $300$ iterations. All
methods use the FR parameter, with HMfr: $\rho=50$, $r=0.4$, $\nu=0.05$, $p_k=y_{k-1}$; iFR:
$p_k=d_{k-1}$, $\theta=1.5$, $\eta=0.03$; JPLJ: $\rho=50$, $\mu=0.4$, $\eta=0.5$, $\xi=0.04$,
$p_k=d_{k-1}$. Quality is measured by
$\mathrm{PSNR}=10\log_{10}\bigl(255^2/\tfrac{1}{MN}\sum_{i,j}(\bar{x}_{i,j}-x_{i,j})^2\bigr)$, with
$x$ the original and $\bar{x}$ the restored image, and efficiency by the number of iterations (Itr),
the number of function evaluations (NF; one gradient is evaluated per function evaluation) and the
CPU time of Phase~II (the time of Phase~I is common to all methods and excluded). All runs were
carried out in the environment of Section~\ref{subsec:unc}, after a warm-up call that is excluded
from the timings.

\begin{figure}[H]
    \centering
    \small
    \makebox[\textwidth][c]{%
    \begin{minipage}{\textwidth}
        \centering
        \begin{subfigure}[b]{0.25\textwidth}
            \centering
            \includegraphics[width=\textwidth]{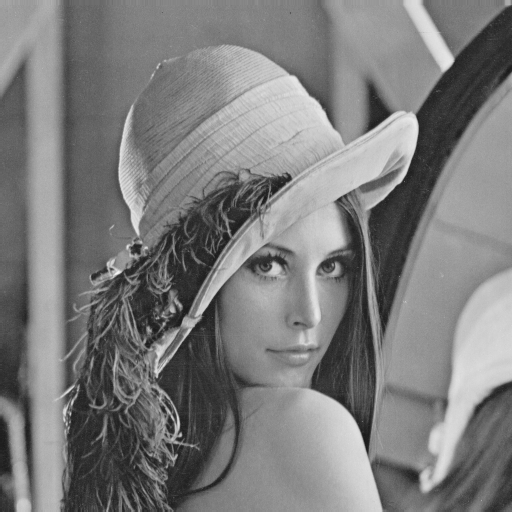}
        \end{subfigure}\hspace{-2.5mm}%
        \begin{subfigure}[b]{0.25\textwidth}
            \centering
            \includegraphics[width=\textwidth]{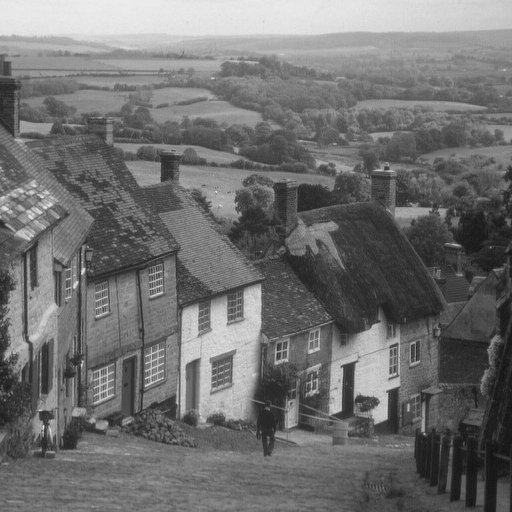}
        \end{subfigure}\hspace{-2.5mm}%
        \begin{subfigure}[b]{0.25\textwidth}
            \centering
            \includegraphics[width=\textwidth]{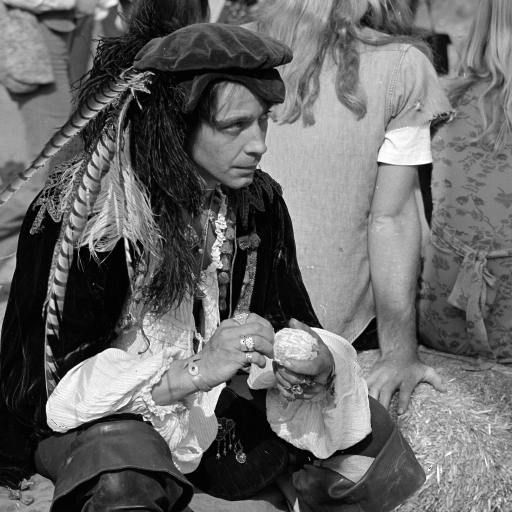}
        \end{subfigure}\hspace{-2.5mm}%
        \begin{subfigure}[b]{0.25\textwidth}
            \centering
            \includegraphics[width=\textwidth]{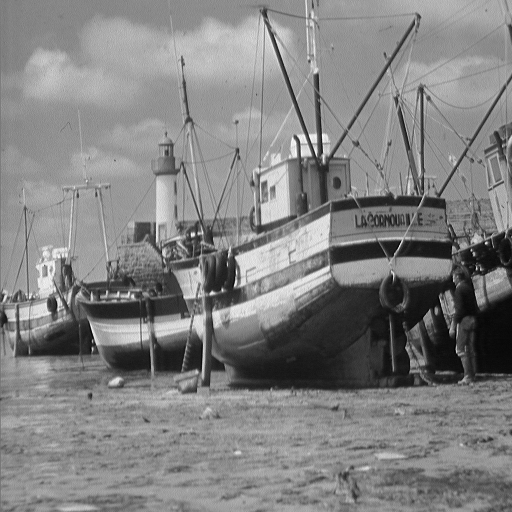}
        \end{subfigure}%

        \vspace{-1.5mm}

        \begin{subfigure}[b]{0.25\textwidth}
            \centering
            \includegraphics[width=\textwidth]{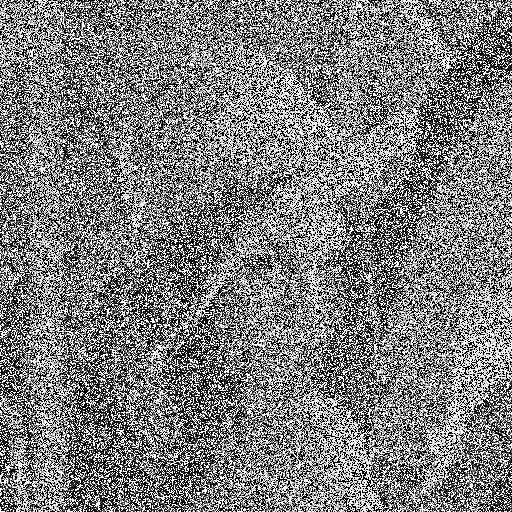}
        \end{subfigure}\hspace{-2.5mm}%
        \begin{subfigure}[b]{0.25\textwidth}
            \centering
            \includegraphics[width=\textwidth]{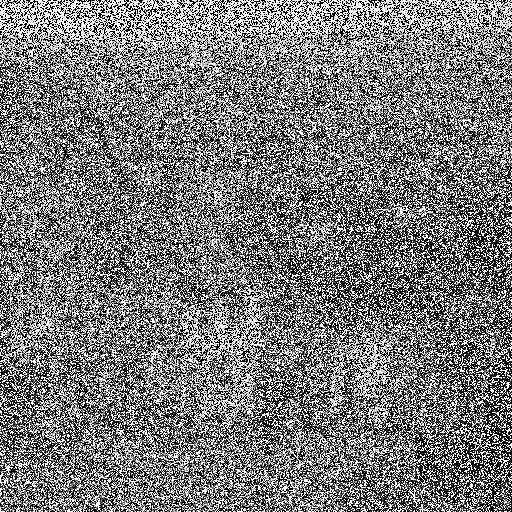}
        \end{subfigure}\hspace{-2.5mm}%
        \begin{subfigure}[b]{0.25\textwidth}
            \centering
            \includegraphics[width=\textwidth]{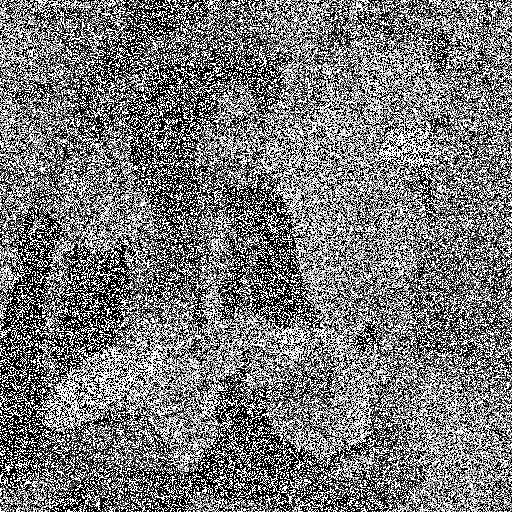}
        \end{subfigure}\hspace{-2.5mm}%
        \begin{subfigure}[b]{0.25\textwidth}
            \centering
            \includegraphics[width=\textwidth]{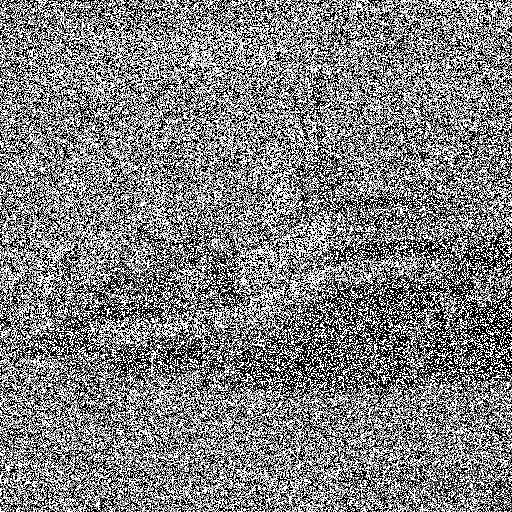}
        \end{subfigure}%

        \vspace{-1.5mm}

        \begin{subfigure}[b]{0.25\textwidth}
            \centering
            \includegraphics[width=\textwidth]{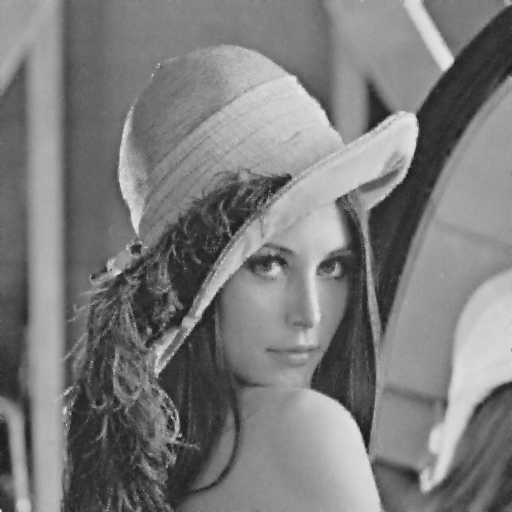}
        \end{subfigure}\hspace{-2.5mm}%
        \begin{subfigure}[b]{0.25\textwidth}
            \centering
            \includegraphics[width=\textwidth]{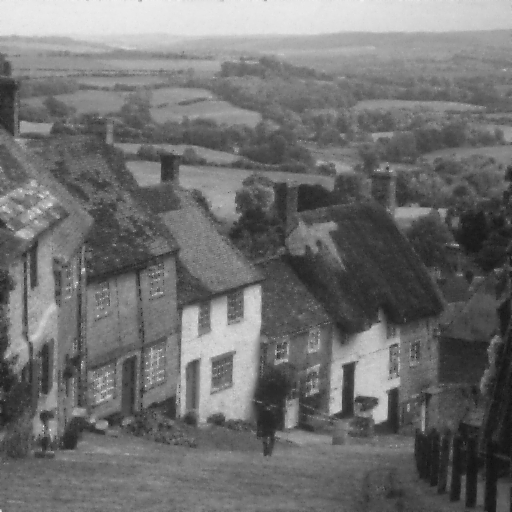}
        \end{subfigure}\hspace{-2.5mm}%
        \begin{subfigure}[b]{0.25\textwidth}
            \centering
            \includegraphics[width=\textwidth]{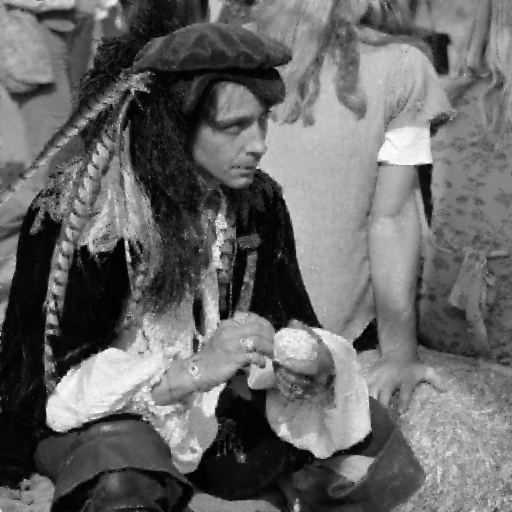}
        \end{subfigure}\hspace{-2.5mm}%
        \begin{subfigure}[b]{0.25\textwidth}
            \centering
            \includegraphics[width=\textwidth]{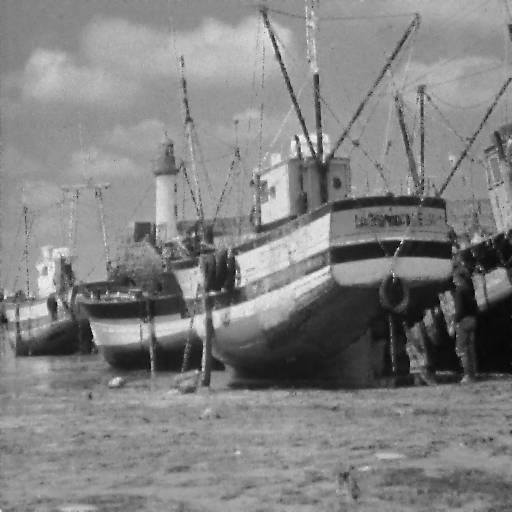}
        \end{subfigure}%

        \vspace{-1.5mm}

        \begin{subfigure}[b]{0.25\textwidth}
            \centering
            \includegraphics[width=\textwidth]{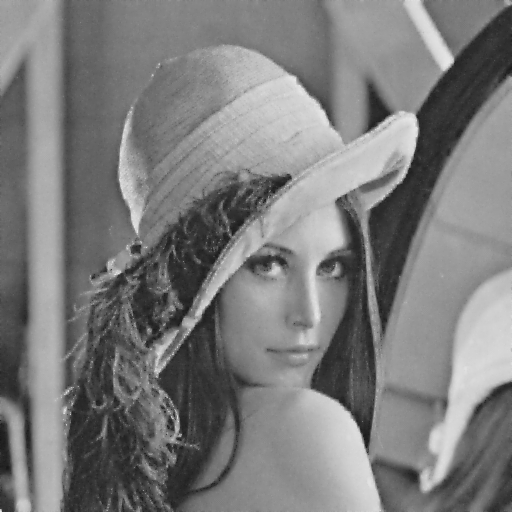}
        \end{subfigure}\hspace{-2.5mm}%
        \begin{subfigure}[b]{0.25\textwidth}
            \centering
            \includegraphics[width=\textwidth]{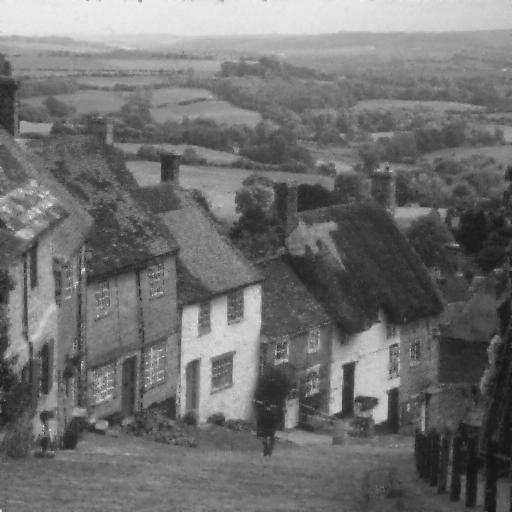}
        \end{subfigure}\hspace{-2.5mm}%
        \begin{subfigure}[b]{0.25\textwidth}
            \centering
            \includegraphics[width=\textwidth]{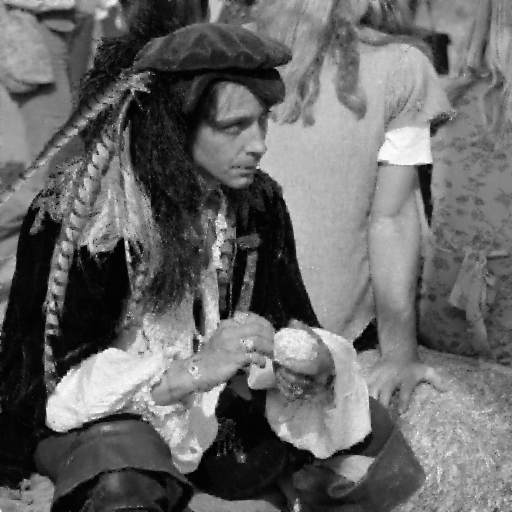}
        \end{subfigure}\hspace{-2.5mm}%
        \begin{subfigure}[b]{0.25\textwidth}
            \centering
            \includegraphics[width=\textwidth]{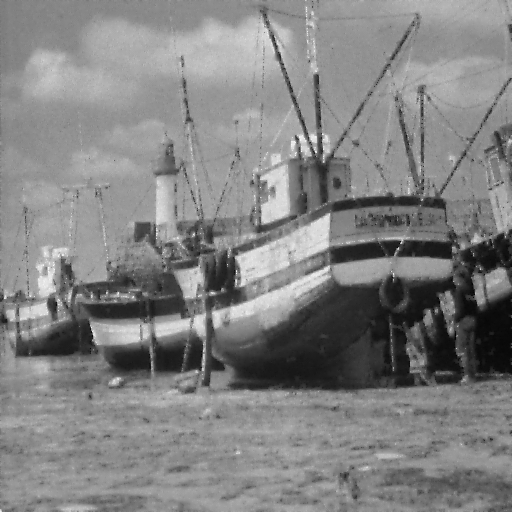}
        \end{subfigure}%

        \vspace{-1.5mm}

        \begin{subfigure}[b]{0.25\textwidth}
            \centering
            \includegraphics[width=\textwidth]{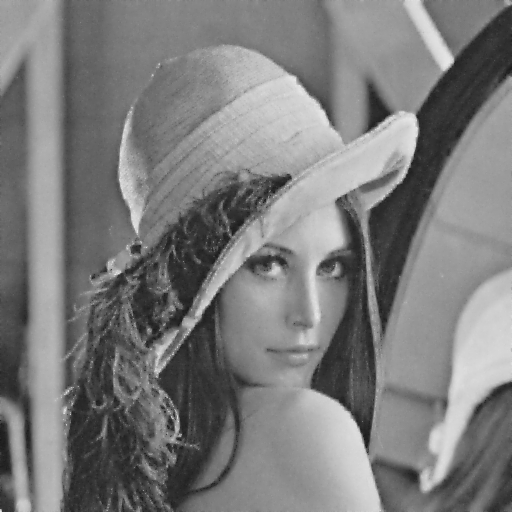}
        \end{subfigure}\hspace{-2.5mm}%
        \begin{subfigure}[b]{0.25\textwidth}
            \centering
            \includegraphics[width=\textwidth]{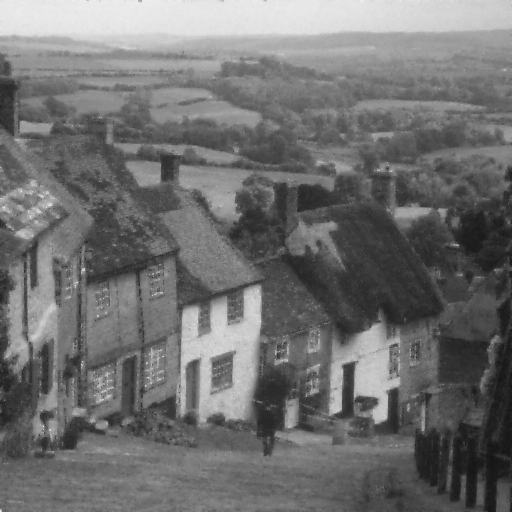}
        \end{subfigure}\hspace{-2.5mm}%
        \begin{subfigure}[b]{0.25\textwidth}
            \centering
            \includegraphics[width=\textwidth]{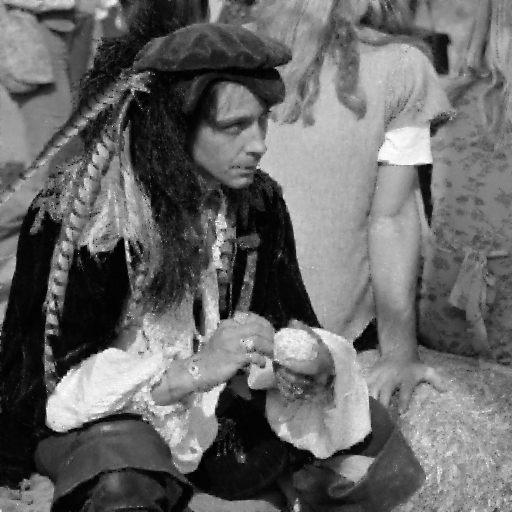}
        \end{subfigure}\hspace{-2.5mm}%
        \begin{subfigure}[b]{0.25\textwidth}
            \centering
            \includegraphics[width=\textwidth]{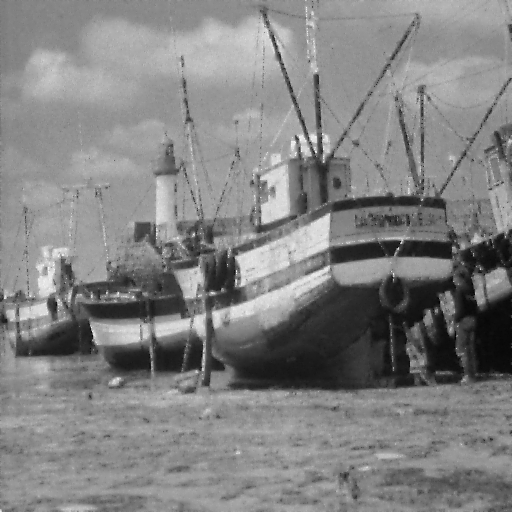}
        \end{subfigure}
    \end{minipage}%
    }

\caption{The original images (first row), the noisy images with 70\% salt-and-pepper noise (second
    row), and the restored images generated by HMfr (third row), iFR (fourth row), and JPLJ (last
    row).}
    \label{fig:restoration_results_70}
\end{figure}

\begin{figure}[H]
    \centering
    \small
    \makebox[\textwidth][c]{%
    \begin{minipage}{\textwidth}
        \centering
        \begin{subfigure}[b]{0.25\textwidth}
            \centering
            \includegraphics[width=\textwidth]{result/lena_original.png}
        \end{subfigure}\hspace{-2.5mm}%
        \begin{subfigure}[b]{0.25\textwidth}
            \centering
            \includegraphics[width=\textwidth]{result/hill_original.png}
        \end{subfigure}\hspace{-2.5mm}%
        \begin{subfigure}[b]{0.25\textwidth}
            \centering
            \includegraphics[width=\textwidth]{result/man512_original.png}
        \end{subfigure}\hspace{-2.5mm}%
        \begin{subfigure}[b]{0.25\textwidth}
            \centering
            \includegraphics[width=\textwidth]{result/boat_original.png}
        \end{subfigure}%

        \vspace{-1.5mm}

        \begin{subfigure}[b]{0.25\textwidth}
            \centering
            \includegraphics[width=\textwidth]{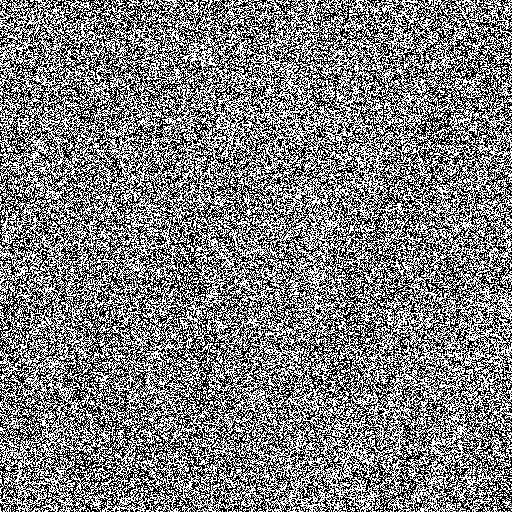}
        \end{subfigure}\hspace{-2.5mm}%
        \begin{subfigure}[b]{0.25\textwidth}
            \centering
            \includegraphics[width=\textwidth]{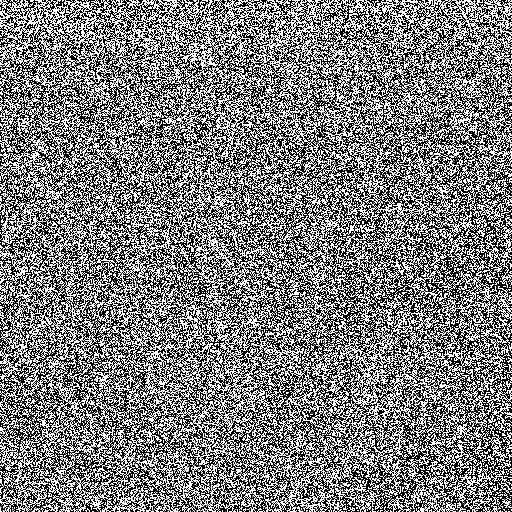}
        \end{subfigure}\hspace{-2.5mm}%
        \begin{subfigure}[b]{0.25\textwidth}
            \centering
            \includegraphics[width=\textwidth]{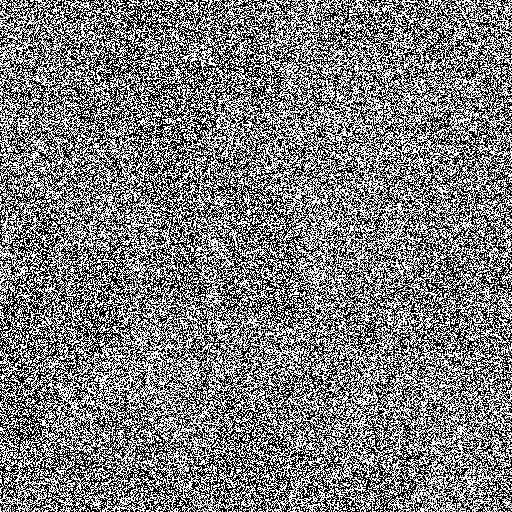}
        \end{subfigure}\hspace{-2.5mm}%
        \begin{subfigure}[b]{0.25\textwidth}
            \centering
            \includegraphics[width=\textwidth]{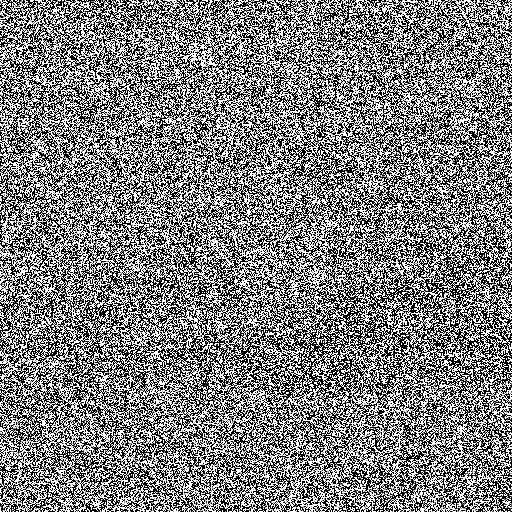}
        \end{subfigure}%

        \vspace{-1.5mm}

        \begin{subfigure}[b]{0.25\textwidth}
            \centering
            \includegraphics[width=\textwidth]{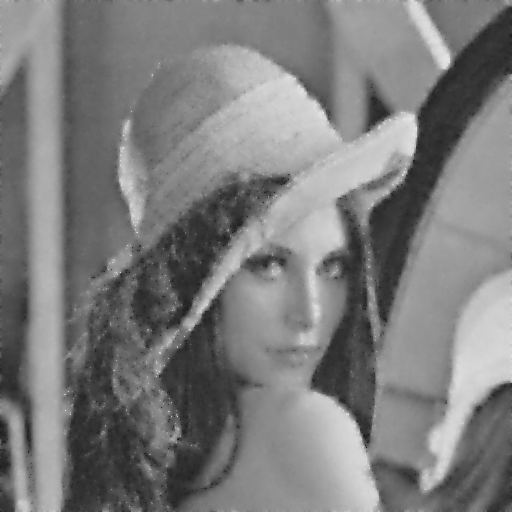}
        \end{subfigure}\hspace{-2.5mm}%
        \begin{subfigure}[b]{0.25\textwidth}
            \centering
            \includegraphics[width=\textwidth]{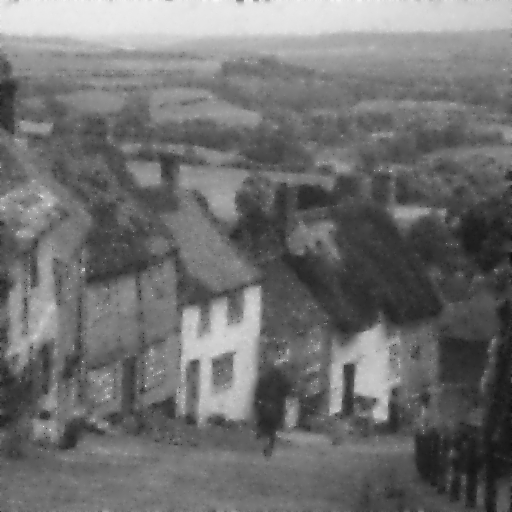}
        \end{subfigure}\hspace{-2.5mm}%
        \begin{subfigure}[b]{0.25\textwidth}
            \centering
            \includegraphics[width=\textwidth]{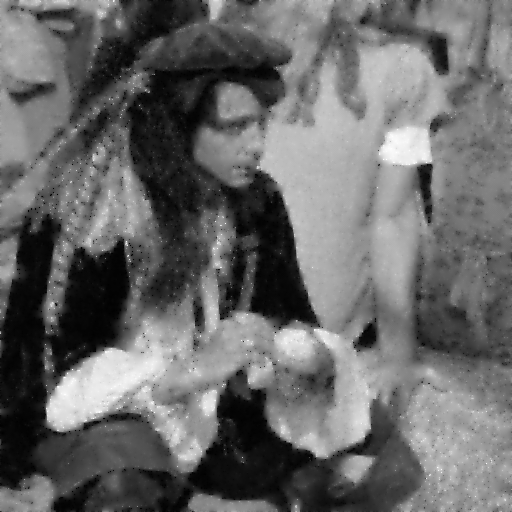}
        \end{subfigure}\hspace{-2.5mm}%
        \begin{subfigure}[b]{0.25\textwidth}
            \centering
            \includegraphics[width=\textwidth]{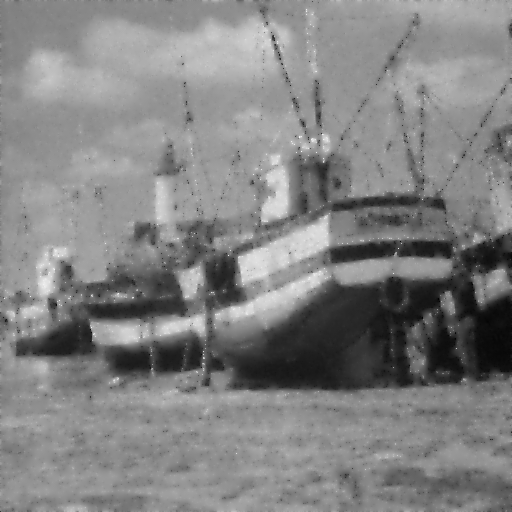}
        \end{subfigure}%

        \vspace{-1.5mm}

        \begin{subfigure}[b]{0.25\textwidth}
            \centering
            \includegraphics[width=\textwidth]{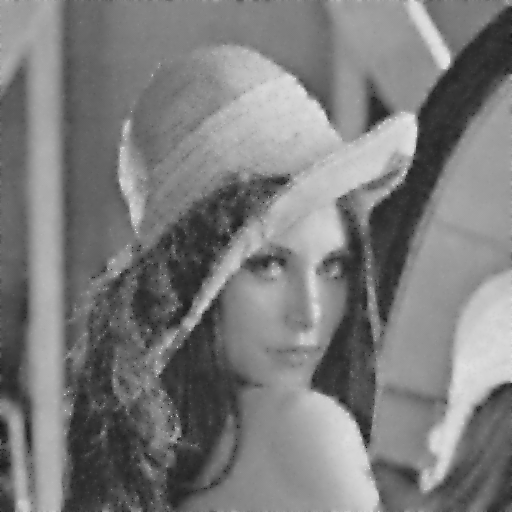}
        \end{subfigure}\hspace{-2.5mm}%
        \begin{subfigure}[b]{0.25\textwidth}
            \centering
            \includegraphics[width=\textwidth]{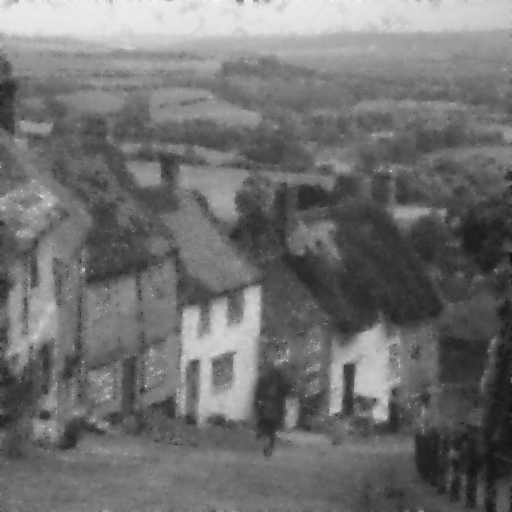}
        \end{subfigure}\hspace{-2.5mm}%
        \begin{subfigure}[b]{0.25\textwidth}
            \centering
            \includegraphics[width=\textwidth]{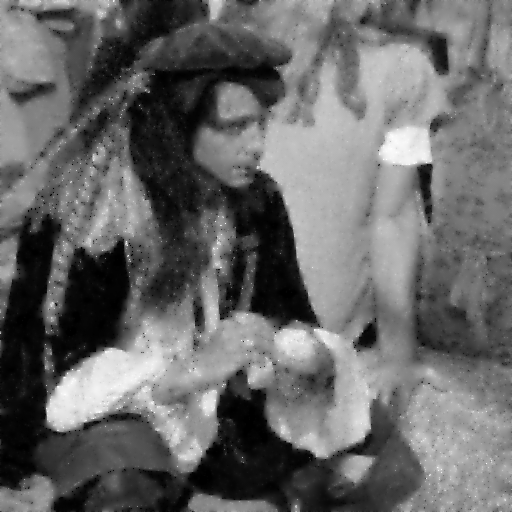}
        \end{subfigure}\hspace{-2.5mm}%
        \begin{subfigure}[b]{0.25\textwidth}
            \centering
            \includegraphics[width=\textwidth]{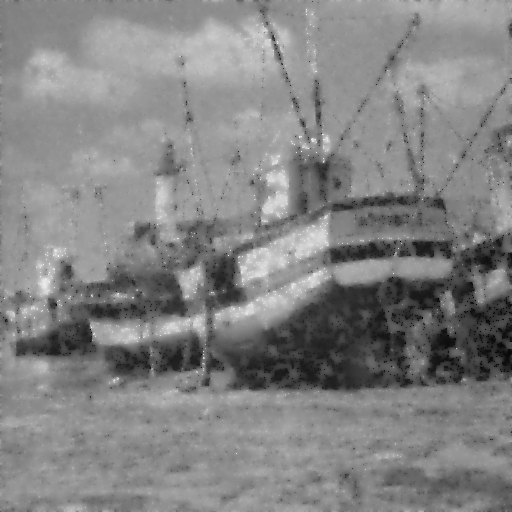}
        \end{subfigure}%

        \vspace{-1.5mm}

        \begin{subfigure}[b]{0.25\textwidth}
            \centering
            \includegraphics[width=\textwidth]{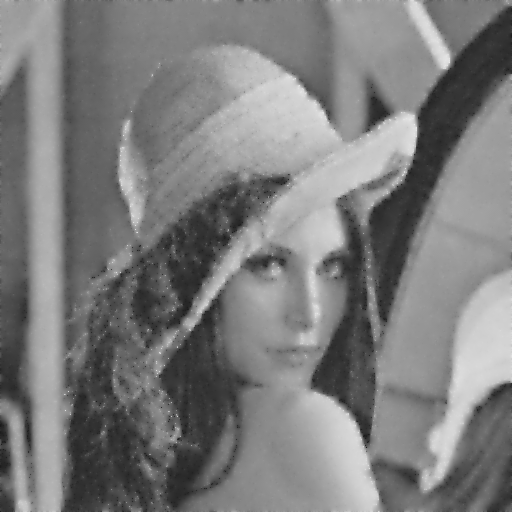}
        \end{subfigure}\hspace{-2.5mm}%
        \begin{subfigure}[b]{0.25\textwidth}
            \centering
            \includegraphics[width=\textwidth]{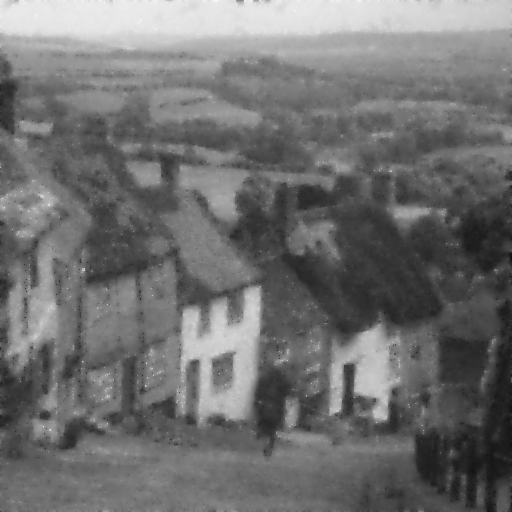}
        \end{subfigure}\hspace{-2.5mm}%
        \begin{subfigure}[b]{0.25\textwidth}
            \centering
            \includegraphics[width=\textwidth]{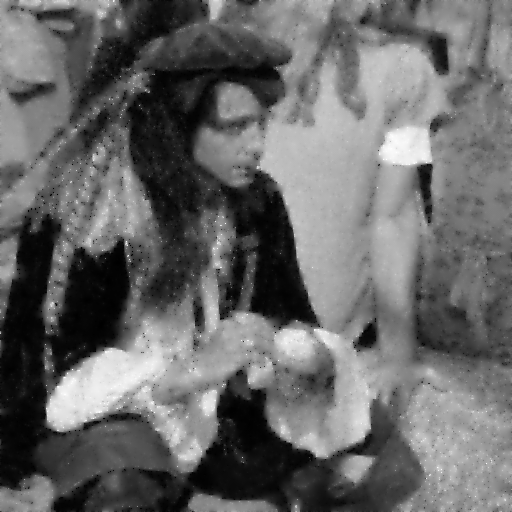}
        \end{subfigure}\hspace{-2.5mm}%
        \begin{subfigure}[b]{0.25\textwidth}
            \centering
            \includegraphics[width=\textwidth]{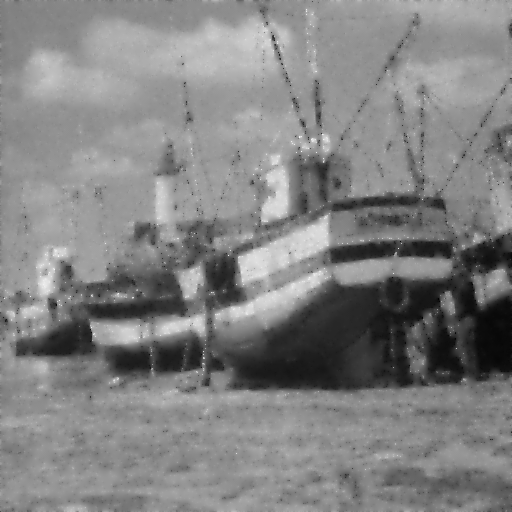}
        \end{subfigure}
    \end{minipage}%
    }

\caption{The original images (first row), the noisy images with 90\% salt-and-pepper noise (second
    row), and the restored images generated by HMfr (third row), iFR (fourth row), and JPLJ (last
    row).}
    \label{fig:restoration_results_90}
\end{figure}

\paragraph{Results.}
Table~\ref{tab:image_restoration_summary} summarizes the 48 runs by noise level (the individual
runs are in Table~S4 of the supplementary material); all runs stopped through the relative-change
criterion after at most 56 iterations. Figures~\ref{fig:restoration_results_70}
and~\ref{fig:restoration_results_90} show the restored images. HMfr attains the highest PSNR in 13
of the 16 cases, JPLJ in 3 and iFR in none (counting ties at the two decimals of the table: 14, 5
and 0). The differences are small: the mean gain of HMfr is $0.16$~dB over iFR (at most $1.35$~dB)
and $0.03$~dB over JPLJ (at most $0.17$~dB), HMfr being better than iFR in 15, and than JPLJ in 13,
of the 16 cases. A paired Wilcoxon signed-rank test over the 16 cases gives $p=6.1\times10^{-5}$
against iFR and $p=2.7\times10^{-3}$ against JPLJ; since the 16 cases come from four images and one
noise realization each, these $p$-values should be read as descriptive, and differences of this size
are not visible in the restored images. Over the 16 cases, Phase~II takes $77.9$~s for HMfr,
$86.6$~s for JPLJ and $87.3$~s for iFR, that is, $10.7\%$ and $10.0\%$ less. The advantage depends
on the noise level. At $30\%$ noise the time of HMfr is $11\%$ above that of iFR and at $50\%$ noise
$15\%$ and $14\%$ above that of iFR and JPLJ, respectively, because these methods need fewer
iterations; at $70\%$ noise HMfr is $4\%$ and $5\%$ faster, and at $90\%$ noise $27\%$ faster than
iFR and $23\%$ faster than JPLJ (pooled over the four images), with fewer iterations and function
evaluations than both. The restart direction is used in $20\%$ of the iterations of HMfr, against
$45\%$ for JPLJ and $66\%$ for iFR, so the spectral direction $-\theta_k g_k+\beta_k d_{k-1}$ is
used in about four out of five iterations. In each of the 48 runs the line search accepted, in
exactly one iteration, a step that did not satisfy both weak Wolfe conditions within the eleven
trial steps. These conclusions are limited by the use of one noise realization per case, four test
images and one machine, so time differences of a few percent should be interpreted with caution.

\begin{table}[t]
\centering
\caption{Summary of the 48 runs (Table~S4 of the supplementary material) by noise level: mean PSNR
(dB), mean number of iterations (Itr), mean number of function evaluations (NF), CPU time of
Phase~II summed over the four images (s), and share of restart iterations among all iterations (Rst,
\%). The best value among the three methods is in bold (restart shares are descriptive and not
ranked).}
\label{tab:image_restoration_summary}
\setlength{\tabcolsep}{3.4pt}
\renewcommand{\arraystretch}{1.08}
\resizebox{\textwidth}{!}{%
\begin{tabular}{lrrrrrrrrrrrrrrr}
\toprule
 & \multicolumn{5}{c}{HMfr} & \multicolumn{5}{c}{iFR} & \multicolumn{5}{c}{JPLJ}\\
\cmidrule(lr){2-6}\cmidrule(lr){7-11}\cmidrule(lr){12-16}
Noise & PSNR & Itr & NF & Time & Rst & PSNR & Itr & NF & Time & Rst & PSNR & Itr & NF & Time & Rst\\
\midrule
30\% & \textbf{34.40} & 18.0 & 52.5 & 8.7 & 22 & 34.33 & \textbf{16.0} & \textbf{47.2} & \textbf{7.8} & 59 & 34.34 & 17.0 & 54.2 & 8.9 & 43 \\
50\% & \textbf{31.84} & 21.0 & 59.2 & 17.0 & 24 & 31.75 & 19.2 & \textbf{52.0} & \textbf{14.8} & 70 & 31.81 & \textbf{18.5} & 52.2 & 14.9 & 41 \\
70\% & \textbf{28.82} & \textbf{21.5} & \textbf{57.5} & \textbf{20.5} & 20 & 28.71 & 26.0 & 60.2 & 21.3 & 66 & 28.77 & 25.2 & 61.0 & 21.5 & 45 \\
90\% & \textbf{24.74} & \textbf{35.2} & \textbf{71.8} & \textbf{31.8} & 17 & 24.36 & 43.8 & 89.0 & 43.3 & 67 & \textbf{24.74} & 43.2 & 93.8 & 41.3 & 47 \\
\midrule
All & \textbf{29.95} & \textbf{23.9} & \textbf{60.2} & \textbf{77.9} & 20 & 29.79 & 26.2 & 62.1 & 87.3 & 66 & 29.92 & 26.0 & 65.3 & 86.6 & 45 \\
\bottomrule
\end{tabular}}
\end{table}

\section{Conclusion}
We introduced a family of spectral restart conjugate gradient methods (HM-SCG) whose spectral
parameter $\theta_k$ guarantees the sufficient descent condition independently of the line search
and of the choice of $\beta_k$, combined with a two-test restart mechanism (bounding of the momentum
term and alignment of consecutive gradients) that bounds the search direction and avoids jamming. We
proved global convergence under the weak Wolfe line search and an $O(\epsilon^{-2})$ iteration
complexity under the Armijo rule. On 139 benchmark problems with the same line search and code base,
HMfr solved more problems (99, against 96 for JPLJ, 90 for KD and 84 for iFR) and, on the problems
solved by all methods, needed fewer iterations than JPLJ, iFR and KD, with fewer function
evaluations than JPLJ and iFR and no difference to KD; FR was the most robust classical parameter,
the alignment test is the component that matters most for efficiency, and the method is insensitive
to $\nu$ and to $\rho\ge50$ but requires a not too small $\rho$. These conclusions are limited to
the present benchmark set, in which 32 problems were solved by none of the variants, and to the
iterations in which the line search returns a Wolfe step ($1.7\%$ of the iterations of HMfr did
not). In edge-preserving image restoration with salt-and-pepper noise, HMfr gave slightly higher
PSNR than iFR and JPLJ (mean gain $0.16$ and $0.03$~dB, differences that are not visible in the
restored images) and a shorter computing time at $70\%$ and $90\%$ noise, but a longer one at $30\%$
and $50\%$ noise. Future work includes a convergence analysis covering the iterations with non-Wolfe
steps and a larger image test set with several noise realizations.

\begin{center}
    \textsc{Author contributions}
\end{center}
\noindent \textbf{Hassan Mohammad:} Conceptualization, Methodology, Formal analysis, Investigation.
\textbf{Muhammad Sulaiman Muhammad:} Methodology, Formal analysis, Investigation, Software.
\textbf{Mohammed Kabir:} Investigation, Software, Validation. \textbf{Hayoung Choi:} Supervision,
Validation, Writing - review \& editing. All authors read and approved the final manuscript.

\vspace{1em}
\begin{center}
    \textsc{Funding}
\end{center}
\noindent The work of Hassan Mohammad and Hayoung Choi was supported by the National Research
Foundation of Korea (NRF) grant funded by the Korea government(MSIT) (No. RS-2022-NR070839 and
RS-2024-00342939).

\vspace{1em}
\begin{center}
    \textsc{Data availability}
\end{center}
\noindent The datasets generated and analyzed during the current study are publicly available in the Google Drive repository
\url{https://drive.google.com/drive/folders/1t0vUYzYDOh7wuHy5hhYF-WeU6gsEap-P?usp=drive_link}.
The repository contains the MATLAB codes of all solvers, the test problems with the corrections
described in the supplementary material, the scripts that reproduce every table and figure, the test
inventory, and the case-level results of all runs (iterations, evaluations, time and status of every
solver on every problem).

\vspace{1em}
\begin{center}
    \textsc{Competing interests}
\end{center}
\noindent The authors declare no competing interests.

		\renewcommand{\refname}{REFERENCES}  %
		
		\bibliographystyle{plain} %

		\bibliography{bibliography}
\end{document}